\documentclass[11pt,a4paper,leqno]{amsart}
\usepackage[T1]{fontenc}
\usepackage[utf8]{inputenc}
\usepackage{lmodern,amsmath,amssymb}
\usepackage{tikz}
\usepackage[a4paper,margin=25mm]{geometry}
\usepackage{xcolor}
\definecolor{linkblue}{rgb}{0,0,0.45}
\usepackage[colorlinks=true,linkcolor=linkblue,citecolor=linkblue,urlcolor=linkblue]{hyperref}
\hypersetup{pdftitle={Reversed Mixed-Norm Space-Time Estimates for the Schr\"odinger Evolution},
  pdfauthor={Ze'ang Lin}}
\numberwithin{equation}{section}
\newtheorem{theorem}{Theorem}[section]
\newtheorem{lemma}[theorem]{Lemma}
\newtheorem{proposition}[theorem]{Proposition}
\newtheorem{corollary}[theorem]{Corollary}
\theoremstyle{remark}
\newtheorem{remark}[theorem]{Remark}
\newcommand{\R}{\mathbb R}
\newcommand{\eps}{\varepsilon}
\newcommand{\mix}[2]{L_x^{#1}L_t^{#2}}
\newcommand{\tp}{\widetilde p}
\newcommand{\tr}{\widetilde r}
\newcommand{\bilnorm}{\|f_1\|_2^{1/2}\|f_2\|_2^{1/2}}
\DeclareMathOperator{\supp}{supp}
\DeclareMathOperator{\dist}{dist}
\title[Reversed mixed-norm estimates]
  {Reversed Mixed-Norm Space-Time Estimates for the Schr\"odinger Evolution}
\author{Ze'ang Lin}

\address{[Graduate School of Chinese Academy of Engineering Physics, 100088, China]}
\email{linzeang25@gscaep.ac.cn}

\begin{document}

\begin{abstract}
We explore reversed mixed-norm estimates for the free Schrödinger evolution in dimensions \(n\geq 3\), focusing on their geometric structure, range of validity and sharp Sobolev regularity. First, by means of linear projections and pushforward measures, we derive global maximal estimates along affine lines from weighted restriction estimates for Frostman measures. By interpolating the maximal bounds with Tao's bilinear restriction estimates, we obtain global mixed-norm estimates on Planchon's critical line. Furthermore, we establish bilinear mixed-norm estimates under arbitrary invertible linear transformations of space-time. We next combine maximal, diagonal and square-function estimates to obtain local smoothing estimates on bounded time intervals at sharp \(L^p\)-Sobolev regularity. In the maximal case, we deduce an estimate at critical Sobolev regularity from the theorem of Du and Li [\emph{J. Funct. Anal.} \textbf{288} (2025), 110737]. Finally, we establish necessary conditions for the global estimates using known maximal counterexamples and identify the limitations of our interpolation method.
\end{abstract}
\maketitle
\enlargethispage{4pt}

\section{Introduction}\label{sec1}
The free Schr\"odinger evolution is given by
\begin{equation}\label{eq1}
Uf(x,t)=e^{it\Delta}f(x)=\int_{\R^n}e^{2\pi i(x\cdot\xi-2\pi t|\xi|^2)}\widehat f(\xi)\,d\xi,
\end{equation}
where $\widehat f(\xi)=\int_{\R^n}e^{-2\pi ix\cdot\xi}f(x)\,dx$. Throughout this article,
$n\ge3$. We investigate the reversed mixed norms $\mix{p}{r}$, in which the time norm is taken
before the space norm. For a measurable set $E\subset\R^n\times\R$, we write
\[
\|F\|_{\mix{p}{r}(E)}=\Bigl(\int_{\R^n}\bigl(\int_{\R}\mathbf1_E(x,t)|F(x,t)|^r\,dt\bigr)^{p/r}dx\Bigr)^{1/p},
\]
with the usual modifications when either exponent is infinite. Norms without a specified
domain are taken over $\R^n\times\R$; $\mix{p}{r}(I)$ denotes $L^p(\R^n;L^r(I))$.

The order of integration plays an important role in capturing the geometry of the evolution. A time norm at
fixed $x$ measures the solution along a vertical line in space-time. Translating the Fourier
support changes this line into a tilted one: if $f_v(x)=e^{2\pi iv\cdot x}h(x)$, then
\begin{equation}\label{eq2}
|Uf_v(x,t)|=|Uh(x-4\pi vt,t)|.
\end{equation}
Thus reversed mixed norms with distinct exponents are not invariant under Galilean
transformations; see Lee--Rogers--Vargas~\cite{LRV} and Li--Miao--Yu~\cite{LMY}. As observed in the previous literature, reversed mixed-norm estimates depend not only on the size of the Fourier support but also on its location. This dependence must be taken into account when rescaling Fourier caps.

We study two forms of reversed mixed-norm estimates: global estimates with $L^2$-based
homogeneous Sobolev data, and finite-time estimates with $L^p$-based data. A common measure-theoretic approach provides the maximal estimates needed for both problems. For the global problem,
it preserves the geometric dependence on the frequency center. For the finite-time problem,
it removes the scale loss before interpolation and frequency summation.

\subsection{Global estimates on the critical line}\label{sec2}
The global estimate has the form
\begin{equation}\label{eq3}
\|Uf\|_{\mix{p}{r}}\le C\|f\|_{\dot H^s},\qquad s=\frac n2-\frac np-\frac2r.
\end{equation}
The value of $s$ is determined by parabolic scaling. Indeed, for
$f_\lambda(x)=\lambda^{n/2}f(\lambda x)$,
\[
 Uf_\lambda(x,t)=\lambda^{n/2}Uf(\lambda x,\lambda^2t),\qquad
 \|Uf_\lambda\|_{\mix{p}{r}}=\lambda^{n/2-n/p-2/r}\|Uf\|_{\mix{p}{r}}.
\]
By considering a suitable wave packet, we obtain the necessary condition
\begin{equation}\label{eq4}
\frac{n+1}{p}+\frac1r\le\frac n2;
\end{equation}
see Proposition~\ref{prop9}. The historical conjecture of Planchon~\cite{Planchon},
as formulated by Lee--Rogers--Vargas~\cite{LRV}, combines this condition with $r\ge2$, subject
to endpoint qualifications. In dimensions $n\ge3$, the maximal-function counterexamples of
Du--Kim--Wang--Zhang~\cite{DKWZ} give the additional necessary condition
$p\ge q_{\rm nec}(n)$, where $q_{\rm nec}(n)$ is defined in \eqref{eq84}; see
Proposition~\ref{prop10}. This excludes some pairs with finite $r$ that satisfy
the wave-packet condition; see Remark~\ref{rem7}. We study sufficient conditions on
the critical line
\begin{equation}\label{eq5}
\frac{n+1}{p}+\frac1r=\frac n2,
\end{equation}
on which $s=1/p-1/r$. Here $\dot H^s$ denotes the completion of Schwartz functions whose
Fourier transforms vanish near the origin, with respect to the norm $\||\xi|^s\widehat
f\|_2$.

Set
\begin{equation}\label{eq6}
\begin{gathered}a_n=\frac{2(n+1)}n,\qquad b_n=\frac{2(n+3)}{n+1},\\
\Phi_n(q)=\frac{2(n+1)((n+2)q-2(n+3))}{n(n+1)q-2(n^2+2n-1)}.\end{gathered}
\end{equation}
The exponent $b_n$ is the threshold in the square-root formulation of the bilinear
restriction theorem of Tao~\cite{Tao}. The function $\Phi_n$ describes the intersection of the interpolation
range with \eqref{eq5}.

For $2\le q<\infty$, let $(W_q)$ denote the following weighted restriction estimate: for
every $C_0>0$ and $\eps>0$,
\begin{equation}\label{eq7}
\|Uh\|_{L^q(d\mu_L)}\le C_{n,\eps,q,C_0}L^\eps\|h\|_2,\qquad L\ge1,\qquad\supp\widehat
h\subset B^n(0,1),
\end{equation}
for every probability Borel measure $\mu$ supported in $B^{n+1}(0,1)$ and satisfying
\begin{equation}\label{eq8}
\mu(B^{n+1}(z,\rho))\le C_0\rho^n,\qquad\mu_L(A)=L^n\mu(A/L).
\end{equation}
The growth bound holds for all $z\in\R^{n+1}$ and $\rho>0$. In particular, the constant in
\eqref{eq7} is uniform over measures with a fixed Frostman constant $C_0$.

We now state our first main result.
\begin{theorem}\label{thm1}
Suppose that $(W_q)$ holds for some $a_n\le q<b_n$. Then \eqref{eq3} holds whenever
\begin{equation}\label{eq9}
2<p<\infty,\quad 2\le r<\infty,\quad \frac{n+1}{p}+\frac1r=\frac n2,\quad\frac qp+\frac{b_n-q}{r}<1.
\end{equation}
\end{theorem}
On the critical line, the last inequality is equivalent to $p>\Phi_n(q)$. Thus the range in
\eqref{eq9} is
\[
 \Phi_n(q)<p\le\frac{2(n+1)}{n-1},\qquad r=\frac{2p}{np-2(n+1)}.
\]
Our argument proves the part $p\le b_n$; the remaining part, including $r=2$, follows from
Lee--Rogers--Vargas \cite{LRV}.

Let $q_n=p_{n+1}^{\mathrm{DL}}$ be the exponent in Du--Li~\cite{DL}.
Their weighted restriction theorem~\cite{DL} gives
$(W_{q_n})$. Since $a_n<q_n<b_n$,
Theorem~\ref{thm1} gives
\begin{equation}\label{eq10}
\Phi_n(q_n)<p\le\frac{2(n+1)}{n-1},\qquad \frac{n+1}{p}+\frac1r=\frac n2.
\end{equation}
Li--Miao--Yu~\cite{LMY} obtain the threshold $\Phi_n(\widetilde
q_n)$, where
\[
 \widetilde q_n=2+\frac4{n+H_n},\qquad H_n=\sum_{j=1}^n\frac1j.
\]
Since $q_n<\widetilde q_n$ and $\Phi_n$ is strictly increasing on
$[a_n,b_n)$, the range in \eqref{eq10} strictly extends that result.
Comparisons with \cite{LMY} refer to the version specified in the
bibliography. Our proof obtains the required bilinear estimates directly
on the full time axis. The endpoint $p=\Phi_n(q_n)$ is not covered by
the present argument.

\subsection{Estimates on bounded time intervals}\label{sec3}
Put $I=[0,1]$. For $\lambda\ge1$, let $f_\lambda$ have Fourier support in
$\{\xi:\lambda/2\le|\xi|\le2\lambda\}$, and set
\begin{equation}\label{eq11}
\alpha(p,r)=n\bigl(1-\frac2p\bigr)-\frac2r.
\end{equation}
We seek estimates of the form
$\|Uf_\lambda\|_{\mix{p}{r}(I)}\lesssim\lambda^{\alpha(p,r)}\|f_\lambda\|_p$. For $p\ge2$
and finite $r$, this gains $2/r$ derivatives over the fixed-time $L^p$ estimate. Following
\cite{LRS,LMY}, we refer to this as local smoothing on a bounded time
interval. The space norm is taken over all of $\R^n$; this is not the spatially weighted
$L^2$ local smoothing estimate. The relation with adjoint restriction and Besov
summation was developed by Lee--Rogers--Seeger~\cite{LRS}.
Li--Yu~\cite{LY} combine maximal and bilinear estimates
with induction on scales to obtain finite-time estimates at
regularities strictly above $\alpha(p,r)$. Their maximal input at
the spatial exponent $a_n$ has a fixed positive scale loss;
see \cite{LY}.
Theorem~\ref{thm2} formulates the approach from maximal and diagonal
estimates to mixed-norm bounds under separate hypotheses. It identifies
the range derived from these two estimates while preserving the sharp
regularity $\alpha(p,r)$.
Proposition~\ref{prop11} shows that $\alpha(p,r)$ cannot be decreased.

For $2\le q<\infty$, write $(M_q)$ for the Schr\"odinger maximal estimate
\begin{equation}\label{eq12}
\bigl\|\sup_{0<t\le R}|Uh(\cdot,t)|\bigr\|_{L^q(B^n(0,R))}\le C_\eps R^\eps\|h\|_2,\qquad
R\ge1,\qquad\supp\widehat h\subset B^n(0,1),
\end{equation}
for every $\eps>0$. Unlike $(W_q)$, this assumption involves only spatial Lebesgue measure.
For $2\le b<\infty$, write $(D_b)$ for the frequency-localized diagonal estimate
\begin{equation}\label{eq13}
\|Uf_\lambda\|_{L^b(\R^n\times I)}\le C_b\lambda^{n-2(n+1)/b}\|f_\lambda\|_b,\qquad\lambda\ge1.
\end{equation}
Here ``diagonal'' means that the spatial and temporal exponents coincide. No additional power
$\lambda^\eps$ is allowed in $(D_b)$.
\begin{theorem}\label{thm2}
Suppose that $(M_q)$ holds for some $2\le q<\infty$. Let $\rho>q$ be such that $(D_b)$ holds
for every $b>\rho$. If
\begin{equation}\label{eq14}
q<p<\infty,\quad \rho<r<\infty,\quad \frac qp+\frac{\rho-q}{r}<1,
\end{equation}
then
\begin{equation}\label{eq15}
\|Uf\|_{\mix{p}{r}(I)}\lesssim\|f\|_{B^{\alpha(p,r)}_{p,p}}\lesssim\|f\|_{H^{\alpha(p,r),p}}.
\end{equation}
\end{theorem}
In (\ref{eq15}), $B^{\alpha(p,r)}_{p,p}$ and $H^{\alpha(p,r),p}$ denote the inhomogeneous
Besov and Sobolev spaces defined in Section~\ref{sec16}. The regularity index
$\alpha(p,r)$ is sharp for each pair in the stated range. At that index, the Besov
summation exponent $p$ is also the largest possible one; see Proposition~\ref{prop12}. The full range of pairs $(p,r)$
may be larger, and $\rho$ is a sufficient threshold for the diagonal estimate. The strict
inequality in (\ref{eq14}) allows the exponent increase in epsilon removal and the
frequency summation of Lee--Rogers--Seeger \cite{LRS}.

For a precise comparison, let $\gamma_{n+1}$ be the exponent in
Li--Yu~\cite{LY}, and set
\[
P_n^{\mathrm{LY}}=
\frac{2(8\gamma_{n+1}+n+1)}{n+4\gamma_{n+1}},
\qquad
R_n^{\mathrm{LY}}=
\frac{8\gamma_{n+1}+n+1}{2\gamma_{n+1}}.
\]
For finite $p\le r$ with $p\ge P_n^{\mathrm{LY}}$ and
$r\ge R_n^{\mathrm{LY}}$, their Theorem~1.3 gives
\[
\|Uf\|_{\mix{p}{r}(I)}
\lesssim_{\eps}\|f\|_{H^{\alpha(p,r)+\eps,p}},
\qquad \eps>0.
\]
Whenever such a pair also satisfies \eqref{eq14},
Theorem~\ref{thm2} attains the exact regularity $\alpha(p,r)$
and gives the Besov bound in \eqref{eq15}.
The relation between the exponent ranges in dimension three is
discussed after Corollary~\ref{cor8}.

\begin{figure}[t]
\centering
\begin{tikzpicture}[x=1.05cm,y=0.8cm,>=stealth,font=\small]
\fill[black!8] (0,0) rectangle (3,3);
\fill[black!23] (3,0)--(3,3)--(5,0)--cycle;
\fill[black!15] (0,3)--(0,4.2)--(2.1,4.2)--(3,3)--cycle;
\draw[->] (0,0)--(5.65,0) node[right] {$1/p$};
\draw[->] (0,0)--(0,4.9) node[above] {$1/r$};
\draw (0,4.2)--(2.1,4.2);
\draw[dashed] (2.1,4.2)--(3,3)--(5,0);
\draw[dotted] (0,3)--(3,3);
\draw[dotted] (3,0)--(3,3);
\draw (2.1,0.07)--(2.1,-0.07) node[below] {$1/c$};
\draw (3,0.07)--(3,-0.07) node[below] {$1/\rho$};
\draw (5,0.07)--(5,-0.07) node[below] {$1/q$};
\draw (0.07,3)--(-0.07,3) node[left] {$1/\rho$};
\draw (0.07,4.2)--(-0.07,4.2) node[left] {$1/2$};
\filldraw[fill=white] (2.1,4.2) circle (1.4pt);
\node[below left] at (0,0) {$0$};
\node[align=center] at (1.45,1.5) {diagonal\\input};
\node[align=center] at (3.65,0.8) {maximal\\gain};
\node[align=center] at (1.1,3.65) {square-function\\gain};
\node[anchor=west] at (3.25,3.65)
  {$q/p+(\rho-q)/r=1$};
\draw[thin] (3.6,3.4)--(3.9,1.68);
\end{tikzpicture}
\caption{The finite-time ranges in reciprocal coordinates, drawn schematically for
$2\le q<\rho<c=2(n+2)/n$. The additional regions come from the maximal and
square-function inputs. Dashed boundaries are excluded. The horizontal boundary
at $1/r=1/2$ is included for $1/p<1/c$.}
\label{fig1}
\end{figure}
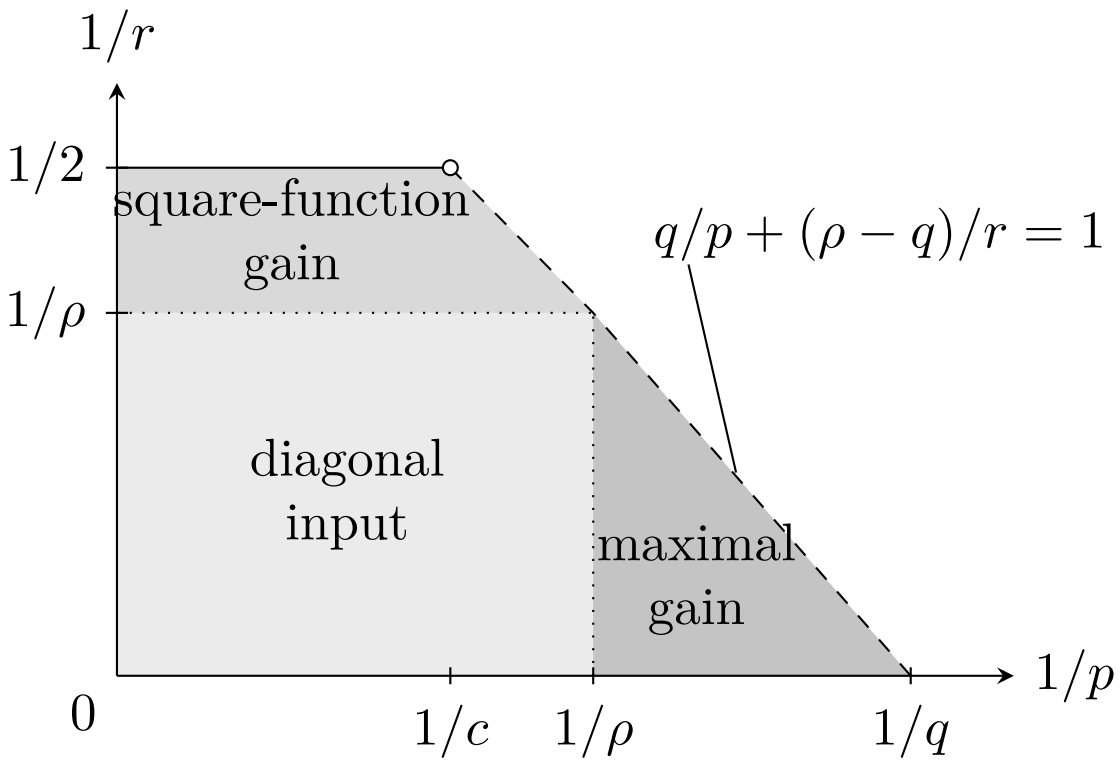

For $p>\rho$ and $r>\rho$, the conclusion already follows from the diagonal estimate and
that summation result. The maximal estimate gives the additional range
\[ q<p\le\rho,\qquad r>\frac{p(\rho-q)}{p-q}. \]
Thus its role is to obtain estimates at spatial exponents below the chosen diagonal
threshold. The theorem also permits $r<p$ when both exponents exceed $\rho$.
When $\rho<2(n+2)/n$, the square-function estimate supplies a complementary range with
$2\le r\le\rho$; see Corollary~\ref{cor7}. Figure~\ref{fig1} displays the
resulting ranges.

The maximal theorem of Du and Li~\cite{DL} shows that $(M_{q_n})$ holds. In
every dimension $n\ge3$, one may take $\rho=b_n$ by Tao \cite{Tao} and
Lee--Rogers--Seeger \cite{LRS}. In dimension three, the
restriction estimate of Borges--Chan--Chen--Liu--Xi--Zhan \cite{BCCLXZ} gives a
smaller threshold. Corollary~\ref{cor8} combines these estimates in dimension
three; the discussion following it records the effect of replacing the
diagonal threshold from Hickman--Rogers~\cite{HR}.

The case $r=\infty$ corresponds to the Schrödinger maximal operator. Our approach also leads to maximal estimates at sharp Sobolev regularity.

\begin{corollary}\label{cor0}
Let $n\ge3$ and $I=[0,1]$. For every $q_n<p<\infty$,
\begin{equation}\label{eq17}
\left\|\sup_{t\in I}|Uf(\cdot,t)|\right\|_{L^p(\R^n)}
\lesssim
\|f\|_{B^{n(1-2/p)}_{p,p}}
\lesssim
\|f\|_{H^{n(1-2/p),p}}.
\end{equation}
For data in $B^{n(1-2/p)}_{p,p}$, the evolution has a
representative continuous in $t\in I$ for almost every $x$.
\end{corollary}

Since $q_n<b_n=2+4/(n+1)$, Corollary~\ref{cor0} extends the
range of spatial exponents in the maximal estimate of
Rogers--Seeger~\cite{RS}, while preserving the sharp
Sobolev regularity $n(1-2/p)$. The corresponding Besov formulation
is already available in their original range; see
\cite{RS}.
The proof combines the maximal theorem of Du and Li~\cite{DL}
with the classical Strichartz estimate~\cite{Strichartz}
and the summation theorem of Lee--Rogers--Seeger~\cite{LRS};
see Section~\ref{sec19}.

\subsection{Geometric structure and outline of the proofs}\label{sec4}

For a surjective linear map $\Pi:\R^{n+1}\to\R^n$, write
\[
J(\Pi)=\sqrt{\det(\Pi\Pi^T)}.
\]
A Borel section $F$ of $\Pi$ induces a measure
$J(\Pi)^{-1}F_*(dx)$ with an $n$-dimensional Frostman bound
independent of both $\Pi$ and the section. Choosing $F(x)$ to nearly
maximize $|Uh|$ along $\Pi^{-1}(x)$ reduces the maximal estimate to
weighted restriction. After epsilon removal, Corollary~\ref{cor2}
gives, under $(W_q)$,
\[
\|M_\Pi Uh\|_{L^a(\R^n)}
\lesssim J(\Pi)^{1/a}\|h\|_2,
\qquad a>q,\quad \supp\widehat h\subset B^n(0,1),
\]
where $M_\Pi Uh(x)=\sup_{\Pi z=x}|Uh(z)|$, with a constant independent
of $\Pi$. This separates the analytic input from the geometry of the
observation fibers. For the projection
$\Pi_v(y,t)=y+4\pi vt$ associated with \eqref{eq2},
\[
J(\Pi_v)=\sqrt{1+16\pi^2|v|^2}.
\]
The factor $J(\Pi_v)^{1/a}$ therefore measures the dependence of the maximal estimate
on the frequency center. Its power is sharp; see Remark~\ref{rem1}.
More generally, Proposition~\ref{prop2} gives
\[
\bigl\||Uf_1Uf_2|^{1/2}\circ A\bigr\|_{\mix{u}{w}}
\lesssim |\det A|^{-1/u}|Ae_t|^{1/u-1/w}\bilnorm
\]
for data with separated Fourier supports in the unit ball and the
exponents obtained there by interpolation. Here $A$ is any invertible
linear map of space-time and
$e_t=(0,\ldots,0,1)$. The constant is independent of $A$, and
Remark~\ref{rem2} gives a matching lower bound for the geometric factor.

The $TT^*$ argument in Lemma~\ref{lem1} removes the local $R^\eps$
loss uniformly over the measure family for every $a>q$.
For translated Fourier supports, the preceding geometric estimate becomes
\[
\|Uf\|_{\mix{a}{\infty}}
\lesssim (1+16\pi^2|v|^2)^{1/(2a)}\|f\|_2,
\qquad \supp\widehat f\subset B(v,1);
\]
see Corollary~\ref{cor4}.
For $p\le b_n$, the strict inequality in \eqref{eq9}
allows us to interpolate the maximal estimate at $a>q$
with Tao's bilinear restriction estimate~\cite{Tao}
at $b>b_n$. We obtain bilinear estimates with the frequency
factor $(1+|v|^2)^{(1/\widetilde p-1/\widetilde r)/2}$,
uniformly for $(\widetilde p,\widetilde r)$ in a neighborhood
of $(p,r)$. After rescaling Fourier caps, we apply the
bilinear-to-linear argument of Lee--Rogers--Vargas~\cite{LRV}
to obtain the unit-annulus estimate.
Littlewood--Paley theory in time completes the proof of
the global estimate.

For the finite-time problem, we apply the same $TT^*$ argument
to graph measures (see Section~\ref{sec11}),
for which $(M_q)$ alone suffices.
By rescaling and spatial localization, we convert the
global maximal estimate for $L^2$ data into a
frequency-localized maximal estimate for $L^a$ data on $I$.
Interpolation with $(D_b)$ gives dyadic mixed-norm estimates,
and the summation theorem of Lee--Rogers--Seeger~\cite{LRS}
yields the exact Sobolev regularity.
The strict inequalities allow the increases in the spatial
exponent needed for the $TT^*$ argument and frequency summation.

\noindent\textit{Notation.} $R$, $N$ and $\delta$ denote a space-time scale, the size
of a frequency center and a cap radius, respectively. We write $A\lesssim B$ if
$A\le CB$, and $A\sim B$ if also $B\lesssim A$. Unless indicated, constants depend only on the dimension, exponents and fixed cutoffs. Finally, we let $\omega_k=|B^k(0,1)|$. Throughout, measures are understood to be positive Borel measures unless specified. 

\noindent\textit{Organization.} Section~\ref{sec5} develops a $TT^*$ argument for epsilon removal and establishes the maximal estimates needed for both problems.
Section~\ref{sec12} proves Theorem~\ref{thm1},
while Section~\ref{sec16} proves Theorem~\ref{thm2}
and derives further finite-time and maximal estimates.
Section~\ref{sec21} discusses necessary conditions, sharpness
and the limitations of the interpolation method.
Appendix~\ref{sec27} proves uniformity over measures. 

\section{Epsilon removal and maximal estimates}\label{sec5}
We first establish a $TT^*$ lemma for epsilon removal. Under $(W_q)$, we apply it to normalized pushforward measures to obtain global maximal estimates along affine fibers with an explicit Jacobian factor. Under $(M_q)$, we apply it to graph measures to obtain the maximal estimate needed in Section~\ref{sec16}.

\subsection{The weighted restriction estimate}\label{sec6}
The weighted restriction theorem of Du--Li~\cite[Theorem~1.2]{DL} gives $(W_{q_n})$, where
$q_n=p^{\mathrm{DL}}_{n+1}$ in their notation. With our Fourier convention,
$Uh(x,t)=E\widehat h(2\pi x,-4\pi^2t)$, where $E$ is the extension operator in
\cite{DL}. This fixed linear change of variables preserves the Frostman growth
bound up to a dimensional constant. The measures in $(W_{q_n})$ need not be
absolutely continuous.

We have
\[
a_n<q_n<\widetilde q_n<b_n.
\]
The comparison $q_n<\widetilde q_n$ is given in \cite{DL}, and
$\widetilde q_n<b_n$ follows from $H_n>1$. Proposition~\ref{prop1}
with $\Pi(x,t)=x$, $p=q_n$ and radius $\sqrt{2}R$ gives $(M_{q_n})$.
The maximal counterexamples in \eqref{eq85} then imply
$q_n\ge q_{\rm nec}(n)>a_n$.

Here the choice of measure may depend on the function. We therefore need the constant in $(W_q)$ to be uniform over these measures. Appendix~\ref{sec27} shows that this uniformity follows from the estimate for each fixed measure.

\subsection{A \texorpdfstring{$TT^*$}{TT*} lemma}\label{sec7}
The following lemma removes the local scale loss with constants uniform
over a family of measures. This uniformity allows the same argument to
apply to the affine-section measures and graph measures used below.
Fix $\chi\in C_c^\infty(B^n(0,1))$, and write
\[ E_\chi g(x,t)=\int e^{2\pi i(x\cdot\xi-2\pi t|\xi|^2)}\chi(\xi)g(\xi)\,d\xi. \]
\begin{lemma}\label{lem1}
Let $2\le q_0<\infty$, and let $\mathfrak M$ be a family of locally finite positive Borel
measures on $\R^{n+1}$. Suppose that, for every $\eta>0$,
\begin{equation}\label{eq18}
\|E_\chi g\|_{L^{q_0}(d\nu;B(z_0,R))}\le C_{\eta,\chi}R^\eta\|g\|_2
\end{equation}
uniformly for $\nu\in\mathfrak M$, $z_0\in\R^{n+1}$, and $R\ge1$. Then, for every $q_0<a<\infty$,
\begin{equation}\label{eq19}
\|E_\chi g\|_{L^a(d\nu)}\le C_{a,\chi}\|g\|_2,\qquad\nu\in\mathfrak M.
\end{equation}
The constant may depend on the constants in \eqref{eq18}, but not on the support or total
mass of $\nu$.
\end{lemma}
\begin{proof}
The kernel of $E_\chi E_{\chi,\nu}^*$ is
\[ K(x,t)=\int e^{2\pi i(x\cdot\xi-2\pi t|\xi|^2)}|\chi(\xi)|^2\,d\xi. \]
For $|x|\le C(1+|t|)$, stationary phase in $\xi$ gives decay $|t|^{-n/2}$ when $|t|\ge1$,
since the Hessian is a nonzero scalar multiple of $tI_n$. For a sufficiently large fixed
$C$, integration by parts applies when $|x|>C(1+|t|)$. Together with boundedness on compact
sets, these estimates give
\begin{equation}\label{eq20}
|K(z)|\le C_\chi(1+|z|)^{-n/2}.
\end{equation}
Choose a smooth partition $1=\sum_{j\ge0}\psi_j$ on space-time, where $\psi_0$ is supported
in a fixed ball and $\psi_j(z)=\psi(2^{-j}z)$ is supported where $|z|\sim2^j$ for $j\ge1$.
Write $K_j=\psi_jK$ and
\[ T_j G(z)=\int K_j(z-w)G(w)\,d\nu(w). \]
The pointwise kernel bound gives
\begin{equation}\label{eq21}
\|T_j\|_{L^1(d\nu)\to L^\infty(d\nu)}\lesssim2^{-jn/2},\qquad j\ge0.
\end{equation}
In the following estimates, $C_\eta$ may depend on $n,q_0,\chi$, the fixed cutoffs, and the
constant in \eqref{eq18}, but not on $j,\nu$, or the cubes introduced below. We claim that
\begin{equation}\label{eq22}
\|T_j\|_{L^{q_0'}(d\nu)\to L^{q_0}(d\nu)}\le C_\eta 2^{2\eta j}.
\end{equation}
Partition $\R^{n+1}$ into half-open cubes of side $2^j$. For any two such cubes $Q,Q'$,
\eqref{eq18} and its dual imply
\[ \|\mathbf1_QE_\chi E_{\chi,\nu}^*\mathbf1_{Q'}\|_{L^{q_0'}(d\nu)\to L^{q_0}(d\nu)}\le
C_\eta 2^{2\eta j}. \]
By Fourier inversion,
\[
\psi_j(z-w)
=\int \widehat{\psi_j}(\zeta)
e^{2\pi i\zeta\cdot z}e^{-2\pi i\zeta\cdot w}\,d\zeta.
\]
Since the exponential factors have modulus one and
$\|\widehat{\psi_j}\|_1\lesssim 1$,
Minkowski's inequality gives
\[
\|1_Q T_j 1_{Q'}\|_{L^{q_0'}(d\nu)\to L^{q_0}(d\nu)}
\le C_\eta 2^{2\eta j}.
\]
The operator $\mathbf1_QT_j\mathbf1_{Q'}$ vanishes unless
$\dist(Q,Q')\lesssim2^j$.
Since the cubes have side length $2^j$, this allows only
a bounded number of $Q'$ for each $Q$, and conversely. Consequently,
\begin{align*}
\|T_jG\|_{L^{q_0}(d\nu)}
 &\le C_\eta2^{2\eta j}\bigl(\sum_{Q'}\|\mathbf1_{Q'}G\|_{L^{q_0'}(d\nu)}^{q_0}\bigr)^{1/q_0}\\
 &\le C_\eta2^{2\eta j}\|G\|_{L^{q_0'}(d\nu)}.
\end{align*}
The last inequality uses $q_0'\le q_0$. This proves \eqref{eq22} uniformly in $j$ and $\nu$.

Interpolating \eqref{eq21} and \eqref{eq22} yields, for $a>q_0$,
\begin{equation}\label{eq23}
\|T_j\|_{L^{a'}(d\nu)\to L^a(d\nu)}\le C2^{j\{2\eta q_0/a-(n/2)(1-q_0/a)\}}.
\end{equation}
Here $C$ is independent of $j$ and $\nu$. Take $\eta=n(a-q_0)/(8q_0)$. The coefficient of $j$
in the exponent is then $-n(a-q_0)/(4a)<0$, so
the operator norms are summable in $j$. For bounded compactly supported $G$, the kernel
identity and this summation give
\[ \|E_{\chi,\nu}^*G\|_2^2=\int(E_\chi E_{\chi,\nu}^*G)\overline G\,d\nu\le
C\|G\|_{L^{a'}(d\nu)}^2. \]
By density and duality, we obtain \eqref{eq19}.
\end{proof}

\subsection{Frostman measures}\label{sec8}
\begin{corollary}\label{cor1}
Assume $(W_{q_0})$. Let $\nu$ be a locally finite positive Borel measure satisfying
\begin{equation}\label{eq24}
\nu(B^{n+1}(z,\rho))\le A\rho^n\qquad(z\in\R^{n+1},\ \rho>0),
\end{equation}
where $A\ge0$. For every $q_0<a<\infty$,
\begin{equation}\label{eq25}
\|E_\chi g\|_{L^a(d\nu)}\le C_{n,q_0,a,\chi}A^{1/a}\|g\|_2.
\end{equation}
The constant is independent of $A$, the support, and the total mass of $\nu$.
\end{corollary}
\begin{proof}
The case $A=0$ is immediate. By replacing $\nu$ with $\nu/A$, it suffices to prove the
estimate when $A=1$. We verify \eqref{eq18} uniformly for this normalized family.
For $R\ge1$, put $L=2R$ and
\[ \rho_0(S)=L^{-n}\nu((z_0+LS)\cap B(z_0,R)). \]
The measure $\rho_0$ is supported in $\overline B(0,1/2)$, has mass $m\le2^{-n}$, and
satisfies $\rho_0(B(z,\rho))\le\rho^n$. Choose a fixed smooth probability measure $\mu_0$
supported in $B(0,1/2)$ with an $n$-dimensional Frostman bound, and set
$\mu=\rho_0+(1-m)\mu_0$. This is an admissible probability measure with a uniform
Frostman constant, and $\mu_L$ dominates the translate by $-z_0$ of
$\nu|_{B(z_0,R)}$.

For $z_0=(x_0,t_0)$, set
\[ g_{z_0}(\xi)=e^{2\pi i(x_0\cdot\xi-2\pi t_0|\xi|^2)}g(\xi). \]
Since $E_\chi g(z_0+z)=E_\chi g_{z_0}(z)$ and $\|g_{z_0}\|_2=\|g\|_2$,
$(W_{q_0})$ gives \eqref{eq18} uniformly in the ball and the measure. Applying Lemma~\ref{lem1} and rescaling the measure
gives \eqref{eq25}.
\end{proof}

\subsection{Maximal estimates along affine lines}\label{sec9}
For a surjective linear map $\Pi:\R^{n+1}\to\R^n$, set
\[ J(\Pi)=\sqrt{\det(\Pi\Pi^T)}. \]
The quantity $J(\Pi)$ is the $n$-dimensional Jacobian of $\Pi$. Each fiber $\Pi^{-1}(x)$ is
an affine line, since $\ker\Pi$ is one-dimensional. The following observation provides the
required uniform measure estimate.
\begin{lemma}\label{lem2}
Let $D\subset\R^n$ be Borel and let $F:D\to\R^{n+1}$ be a Borel section of $\Pi$, that is,
$\Pi F(x)=x$ for $x\in D$. Then the pushforward measure
\[ \nu=J(\Pi)^{-1}F_*(\mathbf1_D\,dx) \]
satisfies
\begin{equation}\label{eq26}
\nu(B^{n+1}(z,\rho))\le\omega_n\rho^n\qquad(z\in\R^{n+1},\ \rho>0).
\end{equation}
\end{lemma}
\begin{proof}
If $\sigma_1,\ldots,\sigma_n$ are the nonzero singular values of $\Pi$, the image of a ball
of radius $\rho$ is an ellipsoid with semiaxes $\rho\sigma_1,\ldots,\rho\sigma_n$. Hence
\begin{equation}\label{eq27}
|\Pi(B^{n+1}(z,\rho))|=\omega_n\rho^n J(\Pi).
\end{equation}
Since $\{x\in D:F(x)\in B^{n+1}(z,\rho)\}\subset\Pi(B^{n+1}(z,\rho))$, the assertion follows.
\end{proof}
\begin{proposition}\label{prop1}
Assume $(W_q)$ in dimension $n$, for some finite $q\ge2$. Let $\Pi:\R^{n+1}\to\R^n$ be
surjective. For $R\ge1$ and $\supp\widehat h\subset B^n(0,1)$, define
\[ M_{\Pi,R}Uh(x)=\max\big\{|Uh(z)|:z\in\overline B^{n+1}(0,R),\ \Pi z=x\big\}, \]
with value zero when the fiber is empty. Then, for every $q\le p\le\infty$ and $\eps>0$,
\begin{equation}\label{eq28}
\|M_{\Pi,R}Uh\|_{L^p(\R^n)}\le C_{n,p,q,\eps}J(\Pi)^{1/p}R^\eps\|h\|_2.
\end{equation}
The constant is independent of $\Pi$ and $R$. When $p=\infty$, the Jacobian factor is
interpreted as one.
\end{proposition}
\begin{proof}
We first prove the estimate for $p=q$. Put $D=\Pi(\overline B^{n+1}(0,R))$. By
Lemma~\ref{lem2}, any Borel section $F:D\to\overline B^{n+1}(0,R)$ defines a measure
satisfying
\begin{equation}\label{eq29}
\nu(B^{n+1}(z,\rho))\le\omega_n\rho^n,\qquad\nu(\R^{n+1})=\omega_n R^n.
\end{equation}
The second identity follows from \eqref{eq27}.

To choose a section where $|Uh|$ is nearly maximal, let
$\Pi^\dagger=\Pi^T(\Pi\Pi^T)^{-1}$ and let $e$ be a unit vector spanning $\ker\Pi$. Since
$\Pi^\dagger x\perp\ker\Pi$, for $x\in D$ we have
\[
 \Pi^{-1}(x)\cap\overline B^{n+1}(0,R)=\{\Pi^\dagger x+s\,a(x)e:-1\le s\le1\},\qquad
a(x)=\sqrt{R^2-|\Pi^\dagger x|^2}.
\]
Since $\widehat h\in L^1$, the solution $Uh$ is continuous. Enumerate a countable dense
subset $\{s_j\}_{j\ge1}$ of $[-1,1]$. Then
\[ M(x):=M_{\Pi,R}Uh(x)=\sup_{j\ge1}|Uh(\Pi^\dagger x+s_j\,a(x)e)|\qquad(x\in D) \]
is Borel, and is extended by zero outside $D$.

Fix $0<\eta<1$. For each $x\in D$, choose the least index $j$ such that
\[ |Uh(\Pi^\dagger x+s_j\,a(x)e)|\ge(1-\eta)M(x), \]
and set $F_\eta(x)=\Pi^\dagger x+s_j\,a(x)e$. Such an index exists by continuity and
density, and every index is admissible when $M(x)=0$. Writing $g_j(x)=|Uh(\Pi^\dagger
x+s_j\,a(x)e)|$, the set $\{x:j_\eta(x)=j\}$ is Borel: it is the intersection of
$\{g_j\ge(1-\eta)M\}$ with $\{g_k<(1-\eta)M\}$ for $k<j$. Thus $j_\eta$, and consequently
$F_\eta$, are Borel measurable. Moreover, $\Pi(F_\eta(x))=x$, hence $F_\eta$ is a Borel
section. Its associated measure $\nu_\eta$ satisfies
\[ (1-\eta)^q\|M\|_q^q\le\int_D|Uh(F_\eta(x))|^q\,dx=J(\Pi)\int|Uh(z)|^q\,d\nu_\eta(z). \]
To obtain the probability measure required in $(W_q)$, set
\[ L=2R,\qquad m=\omega_nR^n,\qquad\mu(E)=m^{-1}\nu_\eta(LE). \]
By \eqref{eq29}, $\mu$ is a probability measure supported in $\overline B^{n+1}(0,1/2)$, and
\[ \mu(B(z,\rho))\le2^n\rho^n,\qquad\mu_L=\frac{L^n}{m}\nu_\eta. \]
The Frostman constant is uniform in $\Pi$ and $\eta$. Therefore \eqref{eq7} gives
\[ \|Uh\|_{L^q(d\nu_\eta)}=\bigl(\frac{\omega_n}{2^n}\bigr)^{1/q}\|Uh\|_{L^q(d\mu_L)}\le
C_\eps R^\eps\|h\|_2. \]
Combining the above estimates and letting $\eta\downarrow0$
gives \eqref{eq28} for $p=q$.

Fourier inversion and the Cauchy--Schwarz inequality give $\|M\|_\infty\lesssim\|h\|_2$.
For $q<p<\infty$, use
\[ \|M\|_p\le\|M\|_q^{q/p}\|M\|_\infty^{1-q/p} \]
and apply the $q$ estimate with loss $R^{\eps p/q}$. The resulting factor is
$J(\Pi)^{1/p}R^\eps$. The case $p=\infty$ is the preceding pointwise bound.
\end{proof}

\begin{corollary}\label{cor2}
Assume $(W_q)$, and let $\Pi:\R^{n+1}\to\R^n$ be surjective. Define
\[ M_\Pi Uh(x)=\sup\{|Uh(z)|:\Pi z=x\}. \]
For every $q<a<\infty$ and $h\in L^2(\R^n)$ with
$\supp\widehat h\subset B^n(0,1)$,
\begin{equation}\label{eq30}
\|M_\Pi Uh\|_{L^a(\R^n)}\le C_{n,q,a}J(\Pi)^{1/a}\|h\|_2.
\end{equation}
The constant is independent of $\Pi$.
\end{corollary}
\begin{proof}
First suppose that $\supp\widehat h\subset B(0,1/2)$, and fix
$\chi\in C_c^\infty(B(0,1))$ equal to one on $B(0,1/2)$. For $R\ge1$, use the section
$F_\eta$ and the measure $\nu_\eta$ from the proof of Proposition~\ref{prop1}.
Lemma~\ref{lem2} gives the growth bound with the fixed constant $A=\omega_n$.
Corollary~\ref{cor1}, applied with $g=\widehat h$, therefore leads to
\begin{align*}
 (1-\eta)\|M_{\Pi,R}Uh\|_a
 &\le J(\Pi)^{1/a}\|E_\chi\widehat h\|_{L^a(d\nu_\eta)}\\
 &\le C_{n,q,a}J(\Pi)^{1/a}\|h\|_2.
\end{align*}
Since the constant is independent of $\eta$ and $R$,
we may let $\eta\downarrow0$ and then $R\uparrow\infty$.
By monotone convergence, we obtain \eqref{eq30}
when $\supp\widehat h\subset B(0,1/2)$.

For $\supp\widehat h\subset B(0,1)$, set
$h_0(X)=2^{-n/2}h(X/2)$ and $S=\operatorname{diag}(2I_n,4)$.
Then
\[
\supp\widehat h_0\subset B(0,1/2),\qquad
\|h_0\|_2=\|h\|_2,\qquad
Uh(z)=2^{n/2}Uh_0(Sz).
\]
Applying the preceding estimate, we obtain
\[
\|M_\Pi Uh\|_a
=2^{n/2}\|M_{\Pi S^{-1}}Uh_0\|_a
\lesssim J(\Pi S^{-1})^{1/a}\|h\|_2.
\]
Since
$\Pi S^{-1}S^{-T}\Pi^T\le\frac14\Pi\Pi^T$,
we have $J(\Pi S^{-1})\le 2^{-n}J(\Pi)$,
which completes the proof.
\end{proof}
While Proposition~\ref{prop1} allows $p=q$ with an
$R^\eps$ loss, the global maximal estimate above holds for $a>q$.

\subsection{Translated Fourier supports}\label{sec10}
For $v\in\R^n$ and $R\ge1$, put
\begin{equation}\label{eq31}
P_R^v=\{(x,t):|t|\le R,\ |x-4\pi vt|\le R\},\qquad\Lambda(v)=\sqrt{1+16\pi^2|v|^2}.
\end{equation}
Its translate with space-time center $(x_0,t_0)$ is
\[ P_R^v(x_0,t_0)=\{(x,t):|t-t_0|\le R,\ |x-x_0-4\pi v(t-t_0)|\le R\}. \]
Estimates on $P_R^v$ extend to its translates
by spatial translation and time evolution of the initial data. For $N\ge1$, write $P_R^N=P_R^{Ne_1}$ and note that
$\Lambda(Ne_1)\sim N$.
Set $D_R^v=\pi_x(P_R^v)$, where $\pi_x$ denotes the
spatial projection.

The Galilean change of variables $y=x-4\pi vt$ straightens the tilted region $P_R^v$ into a
vertical cylinder, while transforming the original time fibers into the affine lines
$\Pi_v^{-1}(x)$, where $\Pi_v(y,t)=y+4\pi vt$. Applying Proposition~\ref{prop1}
and Corollary~\ref{cor2} to that map gives the following estimates.
\begin{corollary}\label{cor3}\label{cor4}
Assume $(W_q)$ and let $\supp\widehat f\subset B^n(v,1)$. For every
$q\le p\le\infty$, $R\ge1$ and $\eps>0$,
\begin{equation}\label{eq32}
\|Uf\|_{\mix{p}{\infty}(P_R^v)}\le
C_{n,p,q,\eps}\Lambda(v)^{1/p}R^\eps\|f\|_2.
\end{equation}
Moreover, for every $q<a<\infty$,
\begin{equation}\label{eq34}
\|Uf\|_{\mix{a}{\infty}}\le C_{n,q,a}\Lambda(v)^{1/a}\|f\|_2.
\end{equation}
The constants are uniform in $v$ and $R$.
\end{corollary}
\begin{proof}
Set $h(x)=e^{-2\pi iv\cdot x}f(x)$. Then $\supp\widehat h\subset B^n(0,1)$,
$\|h\|_2=\|f\|_2$, and
\begin{equation}\label{eq33}
Uf(x,t)=e^{2\pi i(v\cdot x-2\pi t|v|^2)}Uh(x-4\pi vt,t).
\end{equation}
For $\Pi_v(y,t)=y+4\pi vt$, we have
\[
\Pi_v\Pi_v^T=I_n+16\pi^2vv^T,\qquad J(\Pi_v)=\Lambda(v).
\]
The change of variables $y=x-4\pi vt$ sends $P_R^v$ to
$\overline B^n(0,R)\times[-R,R]\subset\overline B^{n+1}(0,\sqrt{2}R)$.
By \eqref{eq33},
\[
\sup_{t\in\R}\mathbf1_{P_R^v}(x,t)|Uf(x,t)|
\le M_{\Pi_v,\sqrt{2}R}Uh(x),\qquad
\sup_{t\in\R}|Uf(x,t)|=M_{\Pi_v}Uh(x).
\]
Proposition~\ref{prop1} and Corollary~\ref{cor2} give
\eqref{eq32} and \eqref{eq34}, respectively.
\end{proof}
In Section~\ref{sec12}, we interpolate this global maximal
estimate with Tao's bilinear restriction estimate~\cite{Tao}.

\begin{remark}\label{rem1}
The factor $J(\Pi)^{1/p}$ is sharp at $R=1$.
Choose a fixed Schwartz function $h$ with
$\supp\widehat h\subset B^n(0,1)$ and $h(0)\ne0$.
By continuity, there exist $0<a<1$ and $c>0$ such that
$|Uh(z)|\ge c$ on $B^{n+1}(0,a)$. Hence
\[
M_{\Pi,1}Uh(x)\ge c
\quad\text{for }x\in\Pi(B^{n+1}(0,a)),
\]
which gives
\[
\|M_{\Pi,1}Uh\|_p
\ge c\big(\omega_n a^n J(\Pi)\big)^{1/p},
\qquad 1\le p<\infty.
\]

Now set $f_v(x)=e^{2\pi iv\cdot x}h(x)$.
For each $x\in\Pi_v(B^{n+1}(0,a))$, the set
\[
\{t:(x-4\pi vt,t)\in B^{n+1}(0,a)\}
\]
is a nonempty open interval. On this interval,
$(x,t)\in P_1^v$ and, by \eqref{eq33},
$|Uf_v(x,t)|\ge c$. Therefore,
\[
\|Uf_v\|_{\mix{p}{\infty}(P_1^v)}
\gtrsim\Lambda(v)^{1/p},
\qquad \|f_v\|_2=\|h\|_2.
\]
This proves sharpness in \eqref{eq32}.
The same lower bounds also establish sharpness in
Corollaries~\ref{cor2} and \ref{cor4}.
\end{remark}
\subsection{Graph measures}\label{sec11}
By complex conjugation and translations in space and time,
$(M_{q_0})$ also holds on cylinders
$B^n(x_0,R)\times[t_0-R,t_0+R]$
with the same $R^\eps$ loss.
\begin{corollary}\label{cor5}
Assume $(M_{q_0})$. For $q_0<a<\infty$,
\begin{equation}\label{eq35}
\bigl\|\sup_{t\in\R}|Uh(\cdot,t)|\bigr\|_{L^a(\R^n)}\lesssim\|h\|_2,\qquad\supp\widehat
h\subset B^n(0,1/2).
\end{equation}
\end{corollary}
\begin{proof}
Fix a Borel set $D\subset\R^n$ and a Borel function $\tau:D\to\R$. Set
\[ F(x)=(x,\tau(x)),\qquad\nu=F_*(\mathbf1_D\,dx). \]
We call $\nu$ a graph measure. Since $\nu(B^{n+1}(z,\rho))\le\omega_n\rho^n$, it is locally finite.
Choose $\chi$ equal to one on $B^n(0,1/2)$. For $z_0=(x_0,t_0)$, $(M_{q_0})$ gives
\[ \int_{B(z_0,R)}|E_\chi g|^{q_0}\,d\nu\le\int_{B^n(x_0,R)}\sup_{|t-t_0|\le R}|E_\chi
g(x,t)|^{q_0}\,dx\lesssim C_\eta R^{\eta q_0}\|g\|_2^{q_0}. \]
The constant is uniform in $D,\tau$, and $z_0$. Lemma~\ref{lem1} therefore gives
\begin{equation}\label{eq36}
\|E_\chi g\|_{L^a(d\nu)}\lesssim \|g\|_2
\end{equation}
uniformly over these graph measures.

Choose a Borel function $\tau:B^n(0,R)\to[-R,R]$ such that
\[ |Uh(x,\tau(x))|\ge(1-\delta)\sup_{|t|\le R}|Uh(x,t)|,\qquad x\in B^n(0,R), \]
where $0<\delta<1$. As in the proof of Proposition~\ref{prop1}, such a
Borel function exists. Applying \eqref{eq36} with
$g=\widehat h$ and letting $\delta\downarrow0$, we obtain
\[
\bigl\|\sup_{|t|\le R}|Uh(\cdot,t)|\bigr\|_{L^a(B^n(0,R))}
\lesssim \|h\|_2.
\]
Letting $R\uparrow\infty$ and using monotone convergence
gives \eqref{eq35}.
\end{proof}
In Section~\ref{sec16}, we use rescaling and spatial
localization to derive frequency-localized maximal
estimates on $I$.

\section{Global reversed mixed-norm estimates}\label{sec12}
The critical-line estimate of Lee--Rogers--Vargas \cite{LRV} gives
Theorem~\ref{thm1} when $p>b_n$, including $r=2$. Throughout the remaining
argument, assume $(W_q)$ and
\begin{equation}\label{eq37}
a_n\le q<b_n,\qquad \Phi_n(q)<p\le b_n,\qquad
\frac{n+1}{p}+\frac1r=\frac n2.
\end{equation}
We combine the global maximal estimate of Corollary~\ref{cor4} with a global
bilinear restriction estimate. Since $p>\Phi_n(q)$, we can interpolate away from the
endpoints to obtain bilinear estimates in a neighborhood
of $(p,r)$, as required for the bilinear-to-linear argument.

\subsection{Global bilinear interpolation}\label{sec13}
For $\lambda>0$, we say that two Fourier supports are $\lambda$-separated if their
distance is at least $\lambda/2$. Set $B(f_1,f_2)=|Uf_1Uf_2|^{1/2}$. We use the following
square-root form of the bilinear restriction theorem of Tao~\cite{Tao}.
\begin{theorem}\label{thm4}
Suppose that the supports of $\widehat f_i$ are $1$-separated subsets of $B(v,1)$. For
every $b>b_n$,
\begin{equation}\label{eq38}
\|B(f_1,f_2)\|_{L^b(\R^{n+1})}\le C_{n,b}\bilnorm,
\end{equation}
uniformly in $v\in\R^n$.
\end{theorem}
The uniformity in $v$ follows from the invariance of the
$L^b(\mathbb R^{n+1})$ norm under the Galilean change of variables.

Interpolating the global maximal estimate along affine
fibers with Tao's bilinear restriction estimate~\cite{Tao} gives
the following result.
\begin{proposition}\label{prop2}
Assume $(W_q)$. Let $q<a<\infty$, $b_n<b<\infty$, and $0<\theta<1$, and define
\[
 \frac1u=\frac{1-\theta}{a}+\frac\theta b,
 \qquad \frac1w=\frac\theta b.
\]
For every invertible linear map $A:\R^{n+1}\to\R^{n+1}$ and all data with
$1$-separated Fourier supports in $B^n(0,1)$,
\begin{equation}\label{eq39}
 \|B(f_1,f_2)\circ A\|_{\mix{u}{w}}
 \le C J(\pi_xA^{-1})^{1/u-1/w}|\det A|^{-1/w}\bilnorm.
\end{equation}
The constant depends on $n,q,a,b,\theta$, but not on $A$.
\end{proposition}
\begin{proof}
Set $\Pi=\pi_xA^{-1}$. For fixed $x$, the points $A(x,t)$, $t\in\R$, run through
the entire fiber $\Pi^{-1}(x)$. Corollary~\ref{cor2} and H\"older's inequality
in space therefore give
\begin{equation}\label{eq40}
 \|B(f_1,f_2)\circ A\|_{\mix{a}{\infty}}
 \le \prod_{i=1}^2\|M_\Pi Uf_i\|_a^{1/2}
 \lesssim J(\Pi)^{1/a}\bilnorm.
\end{equation}
On the other hand, a change of variables and Theorem~\ref{thm4} yield
\[
 \|B(f_1,f_2)\circ A\|_{L^b(\R^{n+1})}
 =|\det A|^{-1/b}\|B(f_1,f_2)\|_{L^b(\R^{n+1})}
 \lesssim |\det A|^{-1/b}\bilnorm.
\]
Writing $F=B(f_1,f_2)\circ A$, H\"older's inequality in time and space gives
\begin{align*}
 \|F\|_{\mix{u}{w}}
 &\le \|F\|_{\mix{a}{\infty}}^{1-\theta}\|F\|_{L^b}^{\theta}\\
 &\lesssim J(\Pi)^{(1-\theta)/a}|\det A|^{-\theta/b}\bilnorm.
\end{align*}
Since $(1-\theta)/a=1/u-1/w$ and $\theta/b=1/w$, this proves \eqref{eq39}.
\end{proof}

\begin{remark}\label{rem2}
The factor in \eqref{eq39} is sharp uniformly in $A$. Let
$e_t=(0,\ldots,0,1)$, $\ell=|Ae_t|$, and $\Pi=\pi_xA^{-1}$. Write
$\Pi^\dagger=\Pi^T(\Pi\Pi^T)^{-1}$ and $e=Ae_t/\ell$. The coordinates
$z=\Pi^\dagger x+se$ have volume element $dz=J(\Pi)^{-1}dx\,ds$.
Along $z=A(x,t)$, one has $ds=\ell\,dt$, so
$\ell=|\det A|J(\Pi)$. Hence the factor in \eqref{eq39} can also be written as
\[
 J(\Pi)^{1/u-1/w}|\det A|^{-1/w}
 =|\det A|^{-1/u}|Ae_t|^{1/u-1/w}.
\]
It depends only on the change of space-time volume and the length of $Ae_t$.

For $E=A^{-1}B^{n+1}(0,\eps)$, its time section above $x$ has length
\[
 |\{t:(x,t)\in E\}|
 =\frac2\ell\bigl(\eps^2-|\Pi^\dagger x|^2\bigr)_+^{1/2}.
\]
In the change of variables $x=(\Pi\Pi^T)^{1/2}y$, we have
$dx=J(\Pi)\,dy$ and $|\Pi^\dagger x|=|y|$. Consequently, for finite $u,w\ge1$,
\begin{equation}\label{eq41}
 \|\mathbf1_E\|_{\mix{u}{w}}
 =C_{n,u,w,\eps}J(\Pi)^{1/u}\ell^{-1/w}
 =C_{n,u,w,\eps}J(\Pi)^{1/u-1/w}|\det A|^{-1/w}.
\end{equation}
Choose two fixed Schwartz functions with $1$-separated Fourier supports in the unit
ball, $L^2$ norm one, and positive values at the origin. By continuity,
$B(f_1,f_2)$ has a positive lower bound on a fixed ball $B^{n+1}(0,\eps)$.
Equation~\eqref{eq41} gives the matching lower bound in \eqref{eq39}, with a
constant independent of $A$.
\end{remark}

For translated Fourier supports, let $h_i(x)=e^{-2\pi iv\cdot x}f_i(x)$ and
$A_v(x,t)=(x-4\pi vt,t)$. Then $|\det A_v|=1$,
$J(\pi_xA_v^{-1})=\Lambda(v)$, and the Galilean identity gives
$B(f_1,f_2)=B(h_1,h_2)\circ A_v$. Proposition~\ref{prop2} therefore implies
\begin{equation}\label{eq42}
 \|B(f_1,f_2)\|_{\mix{u}{w}}
 \lesssim\Lambda(v)^{1/u-1/w}\bilnorm,
 \qquad
 \frac1u=\frac{1-\theta}{a}+\frac\theta b,
 \quad\frac1w=\frac\theta b,
\end{equation}
for $a>q$, $b>b_n$, and $0<\theta<1$. The constant is independent of $v$.
Remark~\ref{rem2} shows that the factor $\Lambda(v)^{1/u-1/w}$ is sharp.
The same two-bump test is used for shifted-frequency estimates by
Lee--Rogers--Seeger~\cite{LRS}.

\begin{proposition}\label{prop3}
Under \eqref{eq37}, there are an open neighborhood $\mathcal U$ of
$(p,r)$ and a constant $C$ such that
\begin{equation}\label{eq43}
\|B(f_1,f_2)\|_{\mix{\tp}{\tr}(\R^{n+1})}
\le C\Lambda(v)^{1/\tp-1/\tr}\bilnorm
\end{equation}
for every $(\tp,\tr)\in\mathcal U$, every $v\in\R^n$, and all $1$-separated data with
Fourier supports in $B(v,1)$.
\end{proposition}
\begin{proof}
\emph{Step 1. Choosing the two interpolation parameters.} Put
$D_n(q)=n(n+1)q-2(n^2+2n-1)$. Since $D_n(a_n)=4$, this denominator is positive in the
stated range. The identity
\begin{equation}\label{eq44}
\Phi_n(q)-q=
\frac{n(n+1)(q-a_n)(b_n-q)}{D_n(q)}\ge0
\end{equation}
gives $p>q$. The critical relation and $p\le b_n$ also give
\[
r\ge\frac{2(n+3)}{n-1}>b_n\ge p.
\]
Define the strict margin
\begin{equation}\label{eq45}
d=1-\frac qp-\frac{b_n-q}{r}
=\frac{D_n(q)\bigl(p-\Phi_n(q)\bigr)}{2(n+1)p}>0.
\end{equation}
Choose
\begin{equation}\label{eq46}
b=b_n+\frac{rd}{2},\qquad
a=\frac{1-b/r}{1/p-1/r},\qquad
\theta=\frac br.
\end{equation}
Indeed,
\[
b_n<b<b_n+rd=r-q(r/p-1)<r,
\qquad
a-q=\frac{d}{2(1/p-1/r)}>0.
\]
Since $b>b_n\ge p$, the formula for $a$ also gives $a<p$. Thus
\[
q<a<p<b<r,\qquad 0<\theta<1,
\qquad
\frac1p=\frac{1-\theta}{a}+\frac\theta b,
\quad \frac1r=\frac\theta b.
\]
Thus \eqref{eq42} proves \eqref{eq43} at $(p,r)$.

\emph{Step 2. Uniformity over nearby exponents.} Keep $b$ fixed as in
\eqref{eq46}. For exponents $(u,w)$ near $(p,r)$, set
\[
a(u,w)=\frac{1-b/w}{1/u-1/w},\qquad \theta(u,w)=\frac bw.
\]
The conditions $2<u<b<w<\infty$ and $a(u,w)>q$ are open and hold at $(p,r)$.
Choose a closed rectangle $Q$ in the reciprocal-exponent plane, with $(1/p,1/r)$ in its
interior, on which these conditions hold. Let $(1/u_j,1/w_j)$, $1\le j\le4$, be its
vertices. Applying \eqref{eq42} with
$a=a(u_j,w_j)$ and $\theta=\theta(u_j,w_j)$ gives
\[
\|B(f_1,f_2)\|_{\mix{u_j}{w_j}}
\le C_j\Lambda(v)^{1/u_j-1/w_j}\bilnorm
\]
for all $v$. Put $C=\max_j C_j$. If
\[
(1/\tp,1/\tr)=\sum_{j=1}^4\lambda_j(1/u_j,1/w_j),
\qquad \lambda_j\ge0,\qquad\sum_{j=1}^4\lambda_j=1,
\]
H\"older's inequality in time and space gives
\[
\|B\|_{\mix{\tp}{\tr}}
\le\prod_{j=1}^4\|B\|_{\mix{u_j}{w_j}}^{\lambda_j}
\le C\Lambda(v)^{1/\tp-1/\tr}\bilnorm.
\]
Taking $\mathcal U$ to be the inverse image of the interior of $Q$ proves the assertion.
In particular, $2<\tp<\tr<\infty$ throughout this neighborhood.
\end{proof}

\subsection{Cap rescaling and the linear estimate}\label{sec14}
The rescaling $\xi=\delta\eta$ sends $B(\xi_0,C_1\delta)$ to
$B(\xi_0/\delta,C_1)$, so we maintain the frequency-center factor in \eqref{eq43}.
\begin{proposition}\label{prop4}
Let $\mathcal U$ be as in Proposition~\ref{prop3}, and fix $C_1,c_1>0$.
Suppose that $\delta>0$, $\xi_0\in\R^n$, and
\[
 \supp\widehat f_i\subset B(\xi_0,C_1\delta),\qquad
 \dist(\supp\widehat f_1,\supp\widehat f_2)\ge c_1\delta.
\]
For every $(\tp,\tr)\in\mathcal U$,
\begin{equation}\label{eq47}
 \|B(f_1,f_2)\|_{\mix{\tp}{\tr}}
 \lesssim
 \delta^{n/2-n/\tp-2/\tr}
 \Lambda(\xi_0/\delta)^{1/\tp-1/\tr}\bilnorm.
\end{equation}
The constant is uniform in $\delta$, $\xi_0$, and the exponent pair; it may depend
on $C_1,c_1$. The dependence on $\delta$ and $\xi_0$ is sharp up to constants,
already when $C_1=1$ and $c_1=1/2$.
In particular, for $0<\delta\le C_0$ and $|\xi_0|\le C_0$,
\begin{equation}\label{eq48}
 \|B(f_1,f_2)\|_{\mix{\tp}{\tr}}
 \lesssim\delta^{n/2-(n+1)/\tp-1/\tr}\bilnorm,
\end{equation}
with a constant that may also depend on $C_0$.
\end{proposition}
\begin{proof}
Define $g_i(y)=\delta^{-n/2}f_i(y/\delta)$. Then
\[
 \|g_i\|_2=\|f_i\|_2,\qquad
 \supp\widehat g_i\subset B(\xi_0/\delta,C_1),\qquad
 Uf_i(x,t)=\delta^{n/2}Ug_i(\delta x,\delta^2t),
\]
and the rescaled supports are separated by at least $c_1$.
To apply Proposition~\ref{prop3}, split the Fourier supports of $g_i$ into
finitely many pieces of diameter at most $c_1/10$. For each pair, choose a point
$\eta_i$ in the respective piece and put
$d=|\eta_1-\eta_2|$ and $\eta_c=(\eta_1+\eta_2)/2$. We have
$c_1\le d\le2C_1$. Dividing the frequencies by $d$ produces
$1$-separated supports in $B(\eta_c/d,1)$, with
\[
\Lambda(\eta_c/d)\lesssim\Lambda(\xi_0/\delta),
\]
where the constant depends only on $C_1,c_1$. The factors from these fixed
rescalings are uniformly bounded over $\mathcal U$. Applying
Proposition~\ref{prop3} to each pair and summing gives
\begin{align*}
 \|B(f_1,f_2)\|_{\mix{\tp}{\tr}}
 &=\delta^{n/2-n/\tp-2/\tr}
   \|B(g_1,g_2)\|_{\mix{\tp}{\tr}}\\
 &\lesssim\delta^{n/2-n/\tp-2/\tr}
   \Lambda(\xi_0/\delta)^{1/\tp-1/\tr}\bilnorm,
\end{align*}
which proves \eqref{eq47}. If $\delta,|\xi_0|\le C_0$, then
\[
 \Lambda(\xi_0/\delta)
 =\delta^{-1}\sqrt{\delta^2+16\pi^2|\xi_0|^2}
 \lesssim C_0\delta^{-1}.
\]
Since $\tp<\tr$, this gives \eqref{eq48}.

For sharpness, take fixed functions $h_i$ as in Remark~\ref{rem2} and set
\[
 f_i(x)=\delta^{n/2}e^{2\pi i\xi_0\cdot x}h_i(\delta x).
\]
Their $L^2$ norms equal one, their Fourier supports lie in $B(\xi_0,\delta)$,
and their separation is at least $\delta/2$. Scaling and the lower bound for the
shear $A_{\xi_0/\delta}$ from Remark~\ref{rem2} give
\[
 \|B(f_1,f_2)\|_{\mix{\tp}{\tr}}
 \gtrsim\delta^{n/2-n/\tp-2/\tr}
 \Lambda(\xi_0/\delta)^{1/\tp-1/\tr}.
\]
The constant is uniform over the compact reciprocal-exponent rectangle chosen
in Proposition~\ref{prop3}.
\end{proof}

We use the bilinear-to-linear principle of
Lee--Rogers--Vargas~\cite{LRV} in the following form.
\begin{proposition}\label{prop5}
Let $2<p<r<\infty$ satisfy \eqref{eq5}. Suppose that, throughout an open neighborhood
of $(p,r)$ and at every cap scale occurring in a Whitney decomposition of frequency pairs
in a fixed unit annulus,
\begin{equation}\label{eq49}
\|B(f_1,f_2)\|_{\mix{\tp}{\tr}}
\le C_{\tp,\tr}\delta^{n/2-(n+1)/\tp-1/\tr}\bilnorm
\end{equation}
whenever
\[
\operatorname{diam}(\supp\widehat f_i)\lesssim\delta
\quad(i=1,2),\qquad
\dist(\supp\widehat f_1,\supp\widehat f_2)\sim\delta.
\]
Then
\begin{equation}\label{eq50}
\|Uf\|_{\mix{p}{r}}\le C\|f\|_2
\end{equation}
for all $f$ with Fourier support in the annulus.
\end{proposition}
Squaring \eqref{eq49} gives the product exponents $(\tp/2,\tr/2)$ and the scale factor
\(
\delta^{n-2(n+1)/\tp-2/\tr}.
\)
These are the product exponents and scaling factor in
\cite{LRV}, with their spatial
exponent denoted here by $p$. The Whitney pairs have comparable diameter
and separation, as required in that formulation. Since
$n-2(n+1)/p-2/r=0$, there is no decay in the cap scale at the target
exponents. The neighborhood estimates supply the perturbations used in
the bilinear-to-linear summation.

\subsection{Summation over annuli}\label{sec15}
\begin{proof}[Proof of Theorem~\ref{thm1}]
The case $p>b_n$ follows from Lee--Rogers--Vargas \cite{LRV}, as noted above. Assume
\eqref{eq37}.

\emph{Step 1. The annular estimate and rescaling.}
Apply the Whitney decomposition of Lee--Rogers--Vargas~\cite{LRV} to frequency
pairs in $\mathcal A=\{\xi:1/2\le|\xi|\le2\}$. Each contributing pair lies in
$B(\xi_0,C_1\delta)$ and has separation at least $c_1\delta$, with fixed
$C_1,c_1>0$. Since $\delta\lesssim1$ and $|\xi_0|\lesssim1$,
\eqref{eq48} gives the bounds required by Proposition~\ref{prop5}, uniformly
over $\mathcal U$. Hence, for $\supp\widehat f\subset\mathcal A$,
\begin{equation}\label{eq51}
\|Uf\|_{\mix{p}{r}}\le C\|f\|_2.
\end{equation}

Start with the dense class
\[
\mathcal D=\{f\in\mathcal S(\R^n):\widehat f\text{ vanishes in a neighborhood of }0\}.
\]
For $f\in\mathcal D$, let $f_k=\Delta_k f$ be a smooth homogeneous Littlewood--Paley
decomposition. Then
\[
\supp\widehat f_k\subset\{2^{k-1}\le|\xi|\le2^{k+1}\},\qquad
\|f\|_{\dot H^s}^2\sim\sum_{k\in\mathbb Z}2^{2ks}\|f_k\|_2^2.
\]
Parabolic rescaling of \eqref{eq51} gives
\begin{equation}\label{eq52}
\|Uf_k\|_{\mix{p}{r}}
\lesssim2^{k(n/2-n/p-2/r)}\|f_k\|_2
=2^{ks}\|f_k\|_2,
\end{equation}
with a constant independent of $k\in\mathbb Z$.

\emph{Step 2. Littlewood--Paley summation in time.} On the full time line, for each fixed
$x$, the temporal Fourier support of $Uf_k(x,\cdot)$ satisfies
\[
\tau=-2\pi|\xi|^2,\qquad |\tau|\sim2^{2k}.
\]
These annuli have bounded overlap. For a finite index interval $\mathcal K\subset\mathbb Z$,
Littlewood--Paley theory in time and the triangle
inequality in $\mix{p/2}{r/2}$ give 
\begin{align*}
\Bigl\|\sum_{k\in\mathcal K}Uf_k\Bigr\|_{\mix{p}{r}}
&\lesssim
\Bigl\|\Bigl(\sum_{k\in\mathcal K}|Uf_k|^2\Bigr)^{1/2}
\Bigr\|_{\mix{p}{r}}\\
&\le
\Bigl(\sum_{k\in\mathcal K}\|Uf_k\|_{\mix{p}{r}}^2\Bigr)^{1/2}
\lesssim
\Bigl(\sum_{k\in\mathcal K}2^{2ks}\|f_k\|_2^2\Bigr)^{1/2}.
\end{align*}
We used $1<r<\infty$ in the first inequality and $p,r\ge2$ in the second.
The same estimate for finite tails gives convergence in $\mix{p}{r}$.

\emph{Step 3. Completion of the proof.}
For $f\in\mathcal D$, we have
\[
\sum_{|k|\le N}f_k\to f
\quad\text{in }\mathcal S(\R^n),
\qquad
\sum_{|k|\le N}Uf_k\to Uf
\quad\text{in }\mathcal S'(\R^{n+1}).
\]
Thus the mixed-norm limit obtained in Step 2 is $Uf$,
which proves \eqref{eq3} on $\mathcal D$.
By density, $U$ extends uniquely to $\dot H^s$
with the same bound.
\end{proof}

\section{Finite-time local smoothing and maximal estimates}\label{sec16}
Throughout this section, $I=[0,1]$ and $\alpha(p,r)=n-2n/p-2/r$, as in \eqref{eq11}. For
$\lambda\ge1$, let $P_\lambda$ be a smooth Fourier multiplier supported where
$\lambda/2\le|\xi|\le2\lambda$. We use the inhomogeneous Sobolev and Besov norms
\begin{align*}
\|f\|_{H^{\beta,p}}&=\|(1-\Delta)^{\beta/2}f\|_p,\\
\|f\|_{B^\beta_{p,\nu}}&=\bigl(\|P_{\le1}f\|_p^\nu+\sum_{j\ge1}2^{j\beta\nu}\|P_{2^j}f\|_p^\nu\bigr)^{1/\nu},\qquad1<p<\infty,\quad1\le\nu<\infty.
\end{align*}
For $\nu=\infty$, the dyadic sum is replaced by a supremum.
The multipliers form a smooth inhomogeneous partition of unity. We first prove the
estimates for Schwartz functions and then extend them by density whenever
the Besov summation exponent is finite.

\subsection{Localization}\label{sec17}
To pass from estimates for $L^2$ data to those for $L^p$
data, we use spatial localization at scale $\lambda$.
\begin{lemma}\label{lem3}
Let $2\le p<\infty$, $1\le r\le\infty$, and $\sigma\in\R$. Suppose that for every
$\lambda\ge1$ and every cube $Q$ of side length $\lambda$,
\begin{equation}\label{eq53}
\|Uh\|_{L_x^p(Q)L_t^r(I)}\le C\lambda^\sigma\|h\|_2
\end{equation}
whenever $\supp\widehat h\subset\{\lambda/4\le|\xi|\le4\lambda\}$, with a constant
independent of $Q$ and $\lambda$. Then
\begin{equation}\label{eq54}
\|Uf_\lambda\|_{\mix{p}{r}(I)}\lesssim\lambda^{\sigma+n(1/2-1/p)}\|f_\lambda\|_p.
\end{equation}
\end{lemma}
\begin{proof}
\emph{Local contribution.} Choose $\widetilde\psi\in C_c^\infty(\R^n)$ supported in
$\{1/4\le|\xi|\le4\}$ and equal to one on $\{1/2\le|\xi|\le2\}$, and write $\widetilde
P_\lambda=\widetilde\psi(D/\lambda)$. Partition $\R^n$ into disjoint cubes $Q$ of side
length $\lambda$, let $Q^*$ be the cube with the same center and side length $C\lambda$, where $C$ is a sufficiently large fixed constant. For $x\in Q$, decompose
\begin{equation}\label{eq55}
Uf_\lambda=U\widetilde P_\lambda(\mathbf1_{Q^*}f_\lambda)+U\widetilde
P_\lambda(\mathbf1_{(Q^*)^c}f_\lambda).
\end{equation}
By \eqref{eq53}, the $L^2$ boundedness of $\widetilde P_\lambda$, and H\"older's inequality,
\begin{align*}
\|U\widetilde P_\lambda(\mathbf1_{Q^*}f_\lambda)\|_{L_x^p(Q)L_t^r(I)}
 &\lesssim\lambda^\sigma\|\mathbf1_{Q^*}f_\lambda\|_2\\
 &\lesssim\lambda^{\sigma+n(1/2-1/p)}\|\mathbf1_{Q^*}f_\lambda\|_p.
\end{align*}
The $\ell^p$ sum over $Q$ is bounded by the right side of \eqref{eq54}, since $\{Q^*\}$
has bounded overlap.

\emph{Tail contribution.} The kernel of $U(t)\widetilde P_\lambda$ is
\[ K_\lambda(z,t)=\lambda^n\int e^{2\pi i\lambda
z\cdot\eta-4\pi^2it\lambda^2|\eta|^2}\widetilde\psi(\eta)\,d\eta. \]
On the support of $\widetilde\psi$, the phase satisfies
\[
\bigl|\nabla_\eta(2\pi\lambda z\cdot\eta-4\pi^2t\lambda^2|\eta|^2)\bigr|
=2\pi\lambda|z-4\pi t\lambda\eta|\gtrsim\lambda|z|
\]
when $t\in I$ and $|z|\ge C_1\lambda$, with $C_1$ sufficiently large.
Integration by parts therefore gives, for every $M$,
\begin{equation}\label{eq56}
|K_\lambda(z,t)|\le C_M\lambda^n(1+\lambda|z|)^{-M},\qquad |z|\ge C_1\lambda,\quad t\in I.
\end{equation}
Take the enlargement large enough that $x\in Q$, $y\notin Q^*$ imply $|x-y|\ge C_1\lambda$.
For every $Q$, the second term in \eqref{eq55} is then bounded on $Q\times I$ by the same
convolution $H_\lambda*|f_\lambda|$, where
\[ H_\lambda(z)=C_M\lambda^n(1+\lambda|z|)^{-M}\mathbf1_{\{|z|\ge C_1\lambda\}}. \]
For each $A>0$, a sufficiently large $M$ gives $\|H_\lambda\|_1\lesssim C_A\lambda^{-A}$.
Young's inequality and $|I|=1$ therefore bound the combined tail by
$C_A\lambda^{-A}\|f_\lambda\|_p$ in $\mix{p}{r}$, including $r=\infty$. Choose $A$ so that
this is at most the right side of \eqref{eq54}.
\end{proof}

\subsection{Proof of Theorem~\ref{thm2}}\label{sec18}
To sum the frequency-localized estimates, we use the following
specialization of Lee--Rogers--Seeger~\cite{LRS}.
\begin{proposition}\label{prop7}
Let $2\le u<p<\infty$ and $1\le v<\infty$. Suppose that
\begin{equation}\label{eq57}
\|Uf_\lambda\|_{\mix{u}{v}(I)}\lesssim\lambda^{n-2n/u-2/v}\|f_\lambda\|_u
\end{equation}
holds uniformly for frequency-localized data. Then, for every $v\le r<\infty$,
\begin{equation}\label{eq58}
\|Uf\|_{\mix{p}{r}(I)}\lesssim\|f\|_{B^{\alpha(p,r)}_{p,p}}\lesssim\|f\|_{H^{\alpha(p,r),p}}.
\end{equation}
The same hypothesis also gives
\begin{equation}\label{eq59}
\bigl\|\sup_{t\in
I}|Uf(\cdot,t)|\bigr\|_p\lesssim\|f\|_{B^{n(1-2/p)}_{p,p}}\lesssim\|f\|_{H^{n(1-2/p),p}}.
\end{equation}
\end{proposition}
\begin{proof}
In \cite{LRS}, take $(p_0,q_0,r_0)=(u,u,v)$ and $(p,q)=(p,p)$. Then
$1/p_0-1/q_0=1/p-1/q=0$ and $p>p_0$. By \eqref{eq57} and the $L^u$ boundedness of $P_\lambda$,
\[
\|UP_\lambda f\|_{\mix{u}{v}(I)}
\lesssim\lambda^{\alpha(u,v)}\|f\|_u.
\]
Since $Uf(x,-t)=\overline{U\overline f(x,t)}$,
the same bound holds on $[-1,1]$.
The summation theorem of Lee--Rogers--Seeger~\cite{LRS}
then gives the first inequalities in \eqref{eq58}
and \eqref{eq59}.

For the Sobolev bounds, write $\Delta_0=P_{\le1}$ and $\Delta_j=P_{2^j}$ for $j\ge1$. Since
$p\ge2$, the sequence-space inequality $\|a\|_{\ell^p}\le\|a\|_{\ell^2}$ and the spatial
Littlewood--Paley characterization imply
\[ \|f\|_{B^\beta_{p,p}}=\Bigl\|\bigl(\sum_{j\ge0}|2^{j\beta}\Delta_jf|^p\bigr)^{1/p}\Bigr\|_p
\le\Bigl\|\bigl(\sum_{j\ge0}|2^{j\beta}\Delta_jf|^2\bigr)^{1/2}\Bigr\|_p\lesssim\|f\|_{H^{\beta,p}}.
\]\end{proof}
We next establish the estimate for one fixed diagonal exponent $b$. For Schwartz functions,
put $M_If(x)=\sup_{t\in I}|Uf(x,t)|$ and $\sigma(p)=n(1-2/p)$.
\begin{proposition}\label{prop8}
Assume $(M_{q_0})$ and $(D_b)$, where $2\le q_0<b<\infty$. If
\begin{equation}\label{eq60}
q_0<p<\infty,\qquad b\le r<\infty,\qquad\frac{q_0}p+\frac{b-q_0}r<1,
\end{equation}
then
\begin{equation}\label{eq61}
\|Uf\|_{\mix{p}{r}(I)}\lesssim\|f\|_{B^{\alpha(p,r)}_{p,p}}\lesssim\|f\|_{H^{\alpha(p,r),p}}.
\end{equation}
For every $q_0<p<\infty$, the same assumptions also give
\begin{equation}\label{eq62}
\|M_If\|_p\lesssim\|f\|_{B^{\sigma(p)}_{p,p}}\lesssim\|f\|_{H^{\sigma(p),p}}.
\end{equation}
For data in $B^{\sigma(p)}_{p,p}$, the evolution has a representative continuous in $t\in I$
for almost every $x$.
\end{proposition}
\begin{proof}
We first deduce the frequency-localized maximal estimate
\begin{equation}\label{eq63}
\|Uf_\lambda\|_{\mix{a}{\infty}(I)}\lesssim_a\lambda^{n-2n/a}\|f_\lambda\|_a,\qquad q_0<a<\infty.
\end{equation}
Let $Q$ have side length $\lambda$ and center $x_Q$, and let $h$ have Fourier support in the
enlarged annulus of Lemma~\ref{lem3}. Put $c_\lambda=8\lambda$ and
$g(X)=c_\lambda^{-n/2}h(x_Q+X/c_\lambda)$. Then $\supp\widehat g\subset B(0,1/2)$,
$\|g\|_2=\|h\|_2$, and
\[ Uh(x,t)=c_\lambda^{n/2}Ug(c_\lambda(x-x_Q),c_\lambda^2t). \]
Corollary~\ref{cor5} gives
\[
\|Uh\|_{L_x^a(Q)L_t^\infty(I)}
\le c_\lambda^{n/2-n/a}\|Ug\|_{\mix{a}{\infty}}
\lesssim_a\lambda^{n/2-n/a}\|h\|_2.
\]
Lemma~\ref{lem3}, with $\sigma=n/2-n/a$, proves \eqref{eq63}.

Interpolate the linear operator $U\widetilde P_\lambda$ between \eqref{eq63} and $(D_b)$.
For $q_0<a<b$ and $0<\theta\le1$, define
\begin{equation}\label{eq64}
\frac1u=\frac{1-\theta}a+\frac\theta b,\qquad\frac1v=\frac\theta b.
\end{equation}
Complex interpolation gives
\begin{equation}\label{eq65}
\|Uf_\lambda\|_{\mix{u}{v}(I)}\lesssim\lambda^{\alpha(u,v)}\|f_\lambda\|_u,
\end{equation}
since
\[ (1-\theta)\bigl(n-\frac{2n}a\bigr)+\theta\bigl(n-\frac{2(n+1)}b\bigr)=n-\frac{2n}u-\frac2v. \]
An enlarged annular cutoff is handled by a fixed finite decomposition into comparable
annuli. The bounded-frequency pieces have a common integrable kernel majorant on $I$.

Suppose first that $q_0<p\le b$. Condition \eqref{eq60} forces $r>b$. Set
$\theta=b/r\in(0,1)$. The strict inequality is equivalent to
\begin{equation}\label{eq66}
\frac1p<\frac{1-b/r}{q_0}+\frac1r.
\end{equation}
Choose $q_0<a<b$ sufficiently close to $q_0$ that
\[ \frac1u=\frac{1-b/r}a+\frac1r>\frac1p. \]
Then \eqref{eq65} holds at $(u,v)=(u,r)$, with $2<u<p$. Proposition~\ref{prop7}
gives \eqref{eq61}. If $p>b$, apply that proposition directly with $(u,v)=(b,b)$. This
requires only $b<p$ and $b\le r$, so it includes $r=b$.

For the maximal estimate, fix $p>q_0$ and choose $q_0<a<u<\min\{p,b\}$. Set
\[
\theta=\frac{1/a-1/u}{1/a-1/b}\in(0,1),\qquad v=\frac b\theta<\infty.
\]
Then \eqref{eq64} holds, so \eqref{eq65} and the maximal conclusion of
Proposition~\ref{prop7} give \eqref{eq62}.

Let $s=\sigma(p)>0$ and choose $f_j\in\mathcal S(\R^n)$
such that $f_j\to f$ in $B^s_{p,p}$.
By \eqref{eq62},
\[
\|Uf_j-Uf_k\|_{L^p(\R^n;C(I))}
\lesssim\|f_j-f_k\|_{B^s_{p,p}}\to0
\]
as $j,k\to\infty$. Hence there exists
$u\in L^p(\R^n;C(I))$ such that
\[
\|Uf_j-u\|_{L^p(\R^n;C(I))}\to0,\qquad
\|u\|_{L^p(\R^n;C(I))}\lesssim\|f\|_{B^s_{p,p}}.
\]
Since $B^s_{p,p}\hookrightarrow L^p$, for every $t\in I$
we have
\[
Uf_j(\cdot,t)\to Uf(\cdot,t)\quad\text{in }\mathcal S'(\R^n),
\qquad
Uf_j(\cdot,t)\to u(\cdot,t)\quad\text{in }L^p(\R^n).
\]
Thus $u$ is a representative of $Uf$, with
$u(\cdot,0)=f$ almost everywhere. By continuity,
$u(x,t)\to f(x)$ as $t\downarrow0$ for almost every $x$.
\end{proof}

\begin{proof}[Proof of Theorem~\ref{thm2}]
By \eqref{eq14}, we may choose $\rho<b<r$ sufficiently close to $\rho$ that
\[ \frac qp+\frac{b-q}r<1. \]
The hypothesis supplies $(D_b)$ at this fixed exponent. Proposition~\ref{prop8},
with $q_0=q$, gives \eqref{eq15}.
\end{proof}

\subsection{Maximal estimates}\label{sec19}
The classical Strichartz estimate~\cite{Strichartz} supplies $(D_b)$ at $b=2(n+2)/n$.
\begin{corollary}\label{cor6}
Suppose $(M_{q_0})$ holds for some $2\le q_0<2(n+2)/n$.
Then \eqref{eq62} holds for every $q_0<p<\infty$.
Moreover, for each $f\in B^{\sigma(p)}_{p,p}$,
we can take $Uf$ such that
$t\mapsto Uf(x,t)$ is continuous on $I$
for almost every $x\in\R^n$, as in Proposition~\ref{prop8}. In particular, the conclusion
holds for $q_n<p<\infty$ with the exponent $q_n$ of Du--Li~\cite{DL}.
\end{corollary}
\begin{proof}
Set $b=2(n+2)/n$. The estimate of Strichartz~\cite{Strichartz} is
$\|Uh\|_{L^b(\R^{n+1})}\lesssim\|h\|_2$. Restrict to $Q\times I$ and apply
Lemma~\ref{lem3} with $p=r=b$ and $\sigma=0$. This yields
\begin{equation}\label{eq67}
\|Uf_\lambda\|_{L^b(\R^n\times
I)}\lesssim\lambda^{n(1/2-1/b)}\|f_\lambda\|_b=\lambda^{n-2(n+1)/b}\|f_\lambda\|_b.
\end{equation}
Thus $(D_b)$ holds, and Proposition~\ref{prop8} applies. Taking $q_0=q_n$, using
Du--Li~\cite{DL} and $2<q_n<b_n<2(n+2)/n$, gives Corollary~\ref{cor0}.
\end{proof}
For example, in dimension three,
\begin{equation}\label{eq68}
\|M_If\|_{L^{11/4}(\R^3)}\lesssim\|f\|_{B^{9/11}_{11/4,11/4}}\lesssim\|f\|_{H^{9/11,11/4}}.
\end{equation}
Note that this estimate holds at the critical Sobolev
index and lies outside the range of Rogers--Seeger~\cite{RS}.

\subsection{Applications and consequences}\label{sec20}
To obtain estimates for smaller time exponents, we
interpolate square-function estimates with the diagonal
estimates $(D_b)$.

\begin{corollary}\label{cor7}
Let $2<\rho<\kappa$. Suppose that $(D_b)$ holds for every $b>\rho$
and that, for every $u>\kappa$,
\[
\|Uf_\lambda\|_{\mix{u}{2}(I)}
\le C_u\lambda^{n-2n/u-1}\|f_\lambda\|_u
\]
holds uniformly for $\lambda\ge1$. If $2\le p<\infty$ and
\begin{equation}\label{eq69}
2\le r\le\rho,\qquad
\frac{\kappa(\rho-2)}p+
\frac{2(\kappa-\rho)}r<\kappa-2,
\end{equation}
then
\begin{equation}\label{eq70}
\|Uf\|_{\mix{p}{r}(I)}
\lesssim\|f\|_{B^{\alpha(p,r)}_{p,p}}
\lesssim\|f\|_{H^{\alpha(p,r),p}}.
\end{equation}
\end{corollary}
\begin{proof}
For $u>\kappa$ and $\rho<b<\kappa$, set
\[
\theta=\frac{1/2-1/r}{1/2-1/b},\qquad
\frac1v=\frac{1-\theta}{u}+\frac\theta b.
\]
Then $0\le\theta<1$, and as $u\downarrow\kappa$ and
$b\downarrow\rho$,
\[
\frac1v\longrightarrow
\frac{\kappa-2-2(\kappa-\rho)/r}{\kappa(\rho-2)}
>\frac1p.
\]
We may therefore choose $u$ and $b$ so that $2<v<p$.
Interpolating $U\widetilde P_\lambda$ between the square-function
estimate and $(D_b)$ gives
\[
\|Uf_\lambda\|_{\mix{v}{r}(I)}
\lesssim\lambda^{\alpha(v,r)}\|f_\lambda\|_v.
\]
Proposition~\ref{prop7} completes the proof. When $r=2$, we take
$\theta=0$, and \eqref{eq69} reduces to $p>\kappa$.
\end{proof}

For $2<r\le\rho$, condition \eqref{eq69} also permits spatial
exponents $p<\kappa$. The frequency-localized square-function estimates of
Lee--Rogers--Seeger~\cite{LRSsq} allow
$\kappa=2(n+2)/n$. In dimension three, we use
\[
q_3=\frac{96}{35},\qquad
\rho_3=\frac{702}{251},\qquad
\kappa_3=\frac{13}{4}.
\]
Du--Li~\cite{DL} give $(M_{q_3})$.
The restriction estimate of
Borges--Chan--Chen--Liu--Xi--Zhan~\cite{BCCLXZ},
together with Lee--Rogers--Seeger~\cite{LRS},
gives $(D_b)$ for every $b>\rho_3$. The square-function input
for every $u>\kappa_3$ follows from
Gan--Oh--Wu~\cite{GOW}.

\begin{corollary}\label{cor8}
Let $n=3$ and $2\le p<\infty$. Suppose that either
\begin{equation}\label{eq71}
\rho_3<r<\infty,\qquad
\frac{q_3}p+\frac{\rho_3-q_3}r<1,
\end{equation}
or
\begin{equation}\label{eq72}
2\le r\le\rho_3,\qquad
\frac{\kappa_3(\rho_3-2)}p+
\frac{2(\kappa_3-\rho_3)}r<\kappa_3-2.
\end{equation}
Then
\begin{equation}\label{eq73}
\|Uf\|_{\mix{p}{r}(I)}
\lesssim\|f\|_{B^{\alpha(p,r)}_{p,p}}
\lesssim\|f\|_{H^{\alpha(p,r),p}}.
\end{equation}
\end{corollary}
\begin{proof}
Apply Theorem~\ref{thm2} with $(q,\rho)=(q_3,\rho_3)$ for
\eqref{eq71}, and Corollary~\ref{cor7} with
$(\rho,\kappa)=(\rho_3,\kappa_3)$ for \eqref{eq72}.
\end{proof}

For $q_3<p<\rho_3$, condition \eqref{eq71} becomes
\[
r>\frac{p(\rho_3-q_3)}{p-q_3}.
\]
Thus the maximal input gives spatial exponents below the diagonal
restriction threshold $\rho_3$. Let $b_H$ denote the four-dimensional
restriction threshold of Hickman--Rogers~\cite{HR}.
Since $q_3<\rho_3<b_H$, keeping the maximal input $q_3$ fixed and
replacing $b_H$ by $\rho_3$ adds the range
\[
\frac{p(\rho_3-q_3)}{p-q_3}<r
\le\frac{p(b_H-q_3)}{p-q_3},\qquad q_3<p<\rho_3,
\]
to the estimates obtained from Theorem~\ref{thm2}.
The regularity in \eqref{eq73} is sharp by
Proposition~\ref{prop11}.

For comparison with Li--Yu~\cite{LY}, the thresholds
defined in Section~\ref{sec3} satisfy $P_3^{\mathrm{LY}}<q_3$.
Their theorem therefore also covers spatial exponents below $q_3$
for sufficiently large time exponents.
Moreover, it applies at spatial exponent $q_3$ for arbitrarily
large finite time exponents. Interpolating these estimates with
the same diagonal inputs $(D_b)$, $b>\rho_3$, gives Sobolev bounds
at every regularity strictly above $\alpha(p,r)$ throughout
\eqref{eq71} when $q_3<p<\rho_3$. The strict inequality in
\eqref{eq71} permits taking the time input finite and $b>\rho_3$.
In this range, the refinement in \eqref{eq73} is the critical regularity
together with the Besov data space $B^{\alpha(p,r)}_{p,p}$.

We next obtain finite-time estimates throughout the range of the
global theorem. On its critical line, the regularity simplifies to
$\alpha(p,r)=2/p$.

\begin{corollary}\label{cor9}
Assume the hypotheses of Theorem~\ref{thm1}, and let $(p,r)$
satisfy \eqref{eq9}. Then
\begin{equation}\label{eq76}
\|Uf_\lambda\|_{\mix{p}{r}(I)}
\lesssim\lambda^{2/p}\|f_\lambda\|_p,
\end{equation}
and
\begin{equation}\label{eq77}
\|Uf\|_{\mix{p}{r}(I)}
\lesssim\|f\|_{B^{2/p}_{p,p}}
\lesssim\|f\|_{H^{2/p,p}}.
\end{equation}
\end{corollary}
\begin{proof}
Restrict Theorem~\ref{thm1} to $Q\times I$ and apply Lemma~\ref{lem3}
with $\sigma=s$. This gives \eqref{eq76}, since
\begin{equation}\label{eq78}
s+n\Bigl(\frac12-\frac1p\Bigr)=\alpha(p,r)=\frac2p.
\end{equation}
For \eqref{eq77}, if $r>b_n$, apply Theorem~\ref{thm2} with $\rho=b_n$:
$(M_q)$ follows from $(W_q)$ by Proposition~\ref{prop1}, and $(D_b)$ holds
for every $b>b_n$ by \cite{Tao,LRS}. If $2\le r\le b_n$, then
\[
p\ge\frac{2(n+1)(n+3)}{n^2+2n-1}>c:=\frac{2(n+2)}n.
\]
Choose $c<u<p$ and apply Proposition~\ref{prop7} with $v=2$, using the
square-function estimate of
Lee--Rogers--Seeger~\cite{LRSsq}.
\end{proof}

\section{Necessary conditions and limitations}\label{sec21}

\subsection{Necessary conditions for global estimates}
\label{sec22}\label{sec23}
The following classical conditions follow from wave-packet and
time-translation tests; see Lee--Rogers--Vargas~\cite{LRV}.

\begin{proposition}\label{prop9}
Suppose that, for some $1\le p,r\le\infty$ and $s\in\R$,
\[
\|Uf\|_{\mix{p}{r}}\le C\|f\|_{\dot H^s}
\]
holds for all Schwartz functions whose Fourier support lies in a
fixed sufficiently small neighborhood of $e_1$. Then
\begin{equation}\label{eq83}
\frac{n+1}{p}+\frac1r\le\frac n2,\qquad r\ge2.
\end{equation}
\end{proposition}
\begin{proof}
Choose $h\in\mathcal S(\R^n)$ with $\supp\widehat h\subset B^n(0,1)$ and
$h(0)\ne0$. For sufficiently small $\delta>0$, set
$f_\delta(x)=\delta^{n/2}e^{2\pi ix_1}h(\delta x)$, so that its Fourier support
lies in the prescribed neighborhood and $\|f_\delta\|_{\dot H^s}\sim1$.
By scaling and \eqref{eq33},
\[
|Uf_\delta(x,t)|
=\delta^{n/2}|Uh(\delta(x-4\pi te_1),\delta^2t)|.
\]
By continuity, $|Uf_\delta(x,t)|\gtrsim\delta^{n/2}$ for
$x\in E_\delta$ and $t\in I_x$, where
\begin{align*}
E_\delta&=\{x=(x_1,x'):0<x_1<c\delta^{-2},\quad
|x'|<c\delta^{-1}\},\\
I_x&=\left\{t:\left|t-\frac{x_1}{4\pi}\right|
<c\delta^{-1}\right\},
\end{align*}
and $c>0$ is sufficiently small and fixed. Thus
\[
\|Uf_\delta\|_{\mix{p}{r}}
\gtrsim\delta^{n/2}|E_\delta|^{1/p}|I_x|^{1/r}
\sim\delta^{n/2-(n+1)/p-1/r}.
\]
Letting $\delta\downarrow0$ gives the first condition.

For the time exponent, choose $g\in\mathcal S(\R^n)$ with Fourier support
in the same neighborhood and $g(0)\ne0$. Set $F_N=\sum_{j=1}^N U(-jT)g$.
For some fixed $a,c_0>0$, we have $|Ug(x,\tau)|\ge c_0$ when
$|x|,|\tau|\le a$. Integration by parts in $\xi_1$ gives, on this set,
\begin{align*}
|Ug(x,\tau+\ell T)|&\lesssim (1+|\ell|T)^{-2},\qquad \ell\ne0,\\
|\langle U(-jT)g,U(-kT)g\rangle|
&\lesssim (1+|j-k|T)^{-2}.
\end{align*}
Thus $\|F_N\|_2\lesssim N^{1/2}$. Taking $T>2a$ sufficiently large,
independently of $N$, we also have
\[
|UF_N(x,jT+\tau)|
\ge |Ug(x,\tau)|-\sum_{k\ne j}|Ug(x,\tau+(j-k)T)|
\ge c_0/2
\]
for $|x|\le a$, $|\tau|\le a$ and $1\le j\le N$.
The time intervals are disjoint and the Fourier support is fixed, so
\[
N^{1/r}\lesssim\|UF_N\|_{\mix{p}{r}}
\lesssim\|F_N\|_{\dot H^s}\lesssim N^{1/2}.
\]
Letting $N\to\infty$ gives $r\ge2$.
\end{proof}

The maximal counterexamples of
Du--Kim--Wang--Zhang~\cite{DKWZ}
give a further restriction. Define
\begin{equation}\label{eq84}
q_{\rm nec}(n):=
\max_{\substack{1\le m\le n\\m\in\mathbb Z}}
\left(2+\frac4{n-1+m+n/m}\right).
\end{equation}
Taking $m=2$ and using $m+n/m\ge2\sqrt n$, we obtain
\[
a_n<2+\frac8{3n+2}\le q_{\rm nec}(n)
\le2+\frac4{n-1+2\sqrt n}<b_n.
\]
Their examples show that
\begin{equation}\label{eq85}
\|\sup_{0<t<R}|Uh(\cdot,t)|\|_{L^q(B^n(0,R))}
\le C_\eps R^\eps\|h\|_2,
\qquad\supp\widehat h\subset B^n(0,1),
\end{equation}
can hold for every $\eps>0$ only if $q\ge q_{\rm nec}(n)$.
We transfer this restriction to the global mixed norm by time
convolution and a low-frequency decomposition.

\begin{proposition}\label{prop10}
Let $2\le p<\infty$ and $1\le r\le\infty$. Suppose that
\begin{equation}\label{eq86}
\|Uf\|_{\mix{p}{r}}\le C\|f\|_2
\end{equation}
holds for all Schwartz functions with
$\supp\widehat f\subset\{1/2\le|\xi|\le2\}$.
Then $p\ge q_{\rm nec}(n)$. The same condition is necessary for
\eqref{eq3}, independently of the Sobolev index.
On the critical line \eqref{eq5}, it is equivalent to
\[
r\le\frac{2q_{\rm nec}(n)}{nq_{\rm nec}(n)-2(n+1)}.
\]
\end{proposition}
\begin{proof}
Proposition~\ref{prop9}, applied to data supported near $e_1$,
implies $p>2$. For data supported in the annulus in
\eqref{eq86}, the temporal Fourier support satisfies
\[
\supp\mathcal F_t[Uf(x,\cdot)]\subset[-8\pi,-\pi/2].
\]
Choose $\chi\in\mathcal S(\R)$ with $\widehat\chi=1$ on a
neighborhood of this interval. Since $Uf=\chi*_t Uf$,
H\"older's inequality and \eqref{eq86} give
\begin{equation}\label{eq87}
\|\sup_{t\in\R}|Uf(\cdot,t)|\|_p
\le \|\chi\|_{r'}\|Uf\|_{\mix{p}{r}}
\lesssim\|f\|_2.
\end{equation}

We extend this estimate to data with Fourier support in the unit ball.
Let $h\in\mathcal S(\R^n)$ satisfy
$\supp\widehat h\subset B^n(0,1)$, and write
$h=\sum_{k\le1}h_k$ using a smooth homogeneous Littlewood--Paley
decomposition, with
\[
\supp\widehat h_k
\subset\{2^{k-1}\le|\xi|\le2^{k+1}\}.
\]
Parabolic rescaling of \eqref{eq87} yields
\[
\|\sup_{t\in\R}|Uh_k(\cdot,t)|\|_p
\lesssim 2^{k\beta}\|h_k\|_2,
\qquad
\beta=n\left(\frac12-\frac1p\right)>0.
\]
For finite partial sums, the triangle inequality and
Cauchy--Schwarz therefore give
\begin{align*}
\left\|\sup_{t\in\R}
\left|\sum_{k=-N}^1 Uh_k(\cdot,t)\right|\right\|_p
&\lesssim\sum_{k=-N}^1 2^{k\beta}\|h_k\|_2\\
&\le
\left(\sum_{k\le1}2^{2k\beta}\right)^{1/2}
\left(\sum_{k\le1}\|h_k\|_2^2\right)^{1/2}
\lesssim\|h\|_2.
\end{align*}
The partial sums converge to $h$ in $L^2$ and have a common
compact Fourier support. Their evolutions consequently converge
uniformly in $(x,t)$, since
\[
\sup_{x,t}|Ug(x,t)|\le\|\widehat g\|_1\lesssim\|g\|_2
\]
for such differences $g$. Fatou's lemma gives
\[
\|\sup_{t\in\R}|Uh(\cdot,t)|\|_p
\lesssim\|h\|_2.
\]
The same approximation argument extends this bound to all $L^2$
data with Fourier support in the unit ball. In particular, \eqref{eq85}
holds with $q=p$. Du--Kim--Wang--Zhang~
\cite{DKWZ} therefore imply $p\ge q_{\rm nec}(n)$.

On a fixed annulus, $\|f\|_{\dot H^s}\sim\|f\|_2$, so the same
condition is necessary for \eqref{eq3}. Finally, on \eqref{eq5},
the identity
\[
\frac1r=\frac n2-\frac{n+1}{p}
\]
gives the stated equivalent bound for $r$.
\end{proof}

\begin{remark}\label{rem7}
For any $a_n<p<q_{\rm nec}(n)$, set
\[
r=\frac{2p}{np-2(n+1)}.
\]
Since $a_n<q_{\rm nec}(n)<b_n$, we have
$2<r<\infty$ and
\[
\frac{n+1}{p}+\frac1r=\frac n2.
\]
Although both necessary conditions in \eqref{eq83}
are satisfied, the global estimate \eqref{eq3} fails
by Proposition~\ref{prop10}, since $p<q_{\rm nec}(n)$.
Thus the wave-packet necessary conditions are not
sufficient even on the critical line.
\end{remark}

\subsection{Sharpness of the finite-time estimates}\label{sec24}
We recall the focusing example of Lee--Rogers--Seeger~\cite{LRS},
which will also supply the functions used below to test the
Besov summation index.

\begin{proposition}\label{prop11}
Suppose that, for some $2\le p<\infty$, $1\le r\le\infty$,
and $\beta\in\R$,
\[
\|Uf_\lambda\|_{\mix{p}{r}(I)}
\lesssim\lambda^\beta\|f_\lambda\|_p
\]
holds uniformly for all $f_\lambda$ with Fourier support in
$\{\lambda/2\le|\xi|\le2\lambda\}$, $\lambda\ge1$.
Then $\beta\ge\alpha(p,r)$.
\end{proposition}
\begin{proof}
Choose $\varphi\in\mathcal S(\R^n)$ with
$\supp\widehat\varphi\subset\{1/2<|\xi|<2\}$ and
$\varphi(0)\ne0$. Fix $t_0=1/2$ and set
\[
h_\lambda(x)=\lambda^n\varphi(\lambda x),\qquad
f_\lambda=U(-t_0)h_\lambda.
\]
Then
\[
\widehat f_\lambda(\xi)=e^{4\pi^2it_0|\xi|^2}
\widehat\varphi(\xi/\lambda),\qquad
U(t_0)f_\lambda=h_\lambda.
\]
In particular, $f_\lambda$ has the required Fourier support and its
evolution is concentrated at scale $\lambda^{-1}$ at time $t_0$.
The dispersive estimate at the fixed time $-t_0$ and the $L^2$
unitarity of $U(t)$ give
\[
\|f_\lambda\|_\infty\lesssim\|h_\lambda\|_1=\|\varphi\|_1,
\qquad \|f_\lambda\|_2=\lambda^{n/2}\|\varphi\|_2.
\]
Consequently, for $2\le p<\infty$,
\[
\|f_\lambda\|_p\le
\|f_\lambda\|_\infty^{1-2/p}\|f_\lambda\|_2^{2/p}
\lesssim\lambda^{n/p}.
\]
On the other hand, parabolic scaling gives
\[
Uf_\lambda(x,t)=\lambda^n U\varphi(\lambda x,\lambda^2(t-t_0)).
\]
By continuity, there exist fixed constants $0<c<1/2$ and $c_0>0$
such that
\[
|Uf_\lambda(x,t)|\ge c_0\lambda^n
\quad\text{if }|x|\le c\lambda^{-1},\quad
|t-t_0|\le c\lambda^{-2}.
\]
Thus
\[
\|Uf_\lambda\|_{\mix{p}{r}(I)}
\gtrsim\lambda^n\lambda^{-n/p}\lambda^{-2/r}.
\]
Comparing with the assumed estimate yields
\[
\lambda^{n-n/p-2/r}\lesssim\lambda^{\beta+n/p}.
\]
Letting $\lambda\to\infty$ gives $\beta\ge\alpha(p,r)$.
\end{proof}
This proves sharpness of the regularity in Theorem~\ref{thm2}
and its finite-time consequences. Taking $r=\infty$ also gives
the sharp index $\sigma(p)=n(1-2/p)$ in
Corollaries~\ref{cor0} and \ref{cor6}.

\begin{proposition}\label{prop12}
Let $2\le p<\infty$, $1\le r\le\infty$, and
$1\le u\le\infty$. If
\begin{equation}\label{eq88}
\|Uf\|_{\mix{p}{r}(I)}
\lesssim\|f\|_{B^{\alpha(p,r)}_{p,u}}
\end{equation}
holds for all Schwartz functions, then $u\le p$.
\end{proposition}
\begin{proof}
We normalize the preceding focusing functions and separate them in
frequency and space. Write $\alpha=\alpha(p,r)$ and set
\[
g_\lambda=\lambda^{-\alpha-n/p}f_\lambda,
\]
where $f_\lambda$ is the function used in
Proposition~\ref{prop11}. Then
$\lambda^\alpha\|g_\lambda\|_p\lesssim1$ and
\begin{equation}\label{eq89}
|Ug_\lambda(x,t)|\ge c_0\lambda^{n/p+2/r}
\quad (|x|\le c\lambda^{-1},\ |t-t_0|\le c\lambda^{-2}).
\end{equation}

Choose $\lambda_j=2^{Lj}$ with a fixed integer $L$
large enough that, for each $k$, $P_{2^k}g_{\lambda_j}$
is nonzero for at most one $j$.
For each $N$, set
\[
x_j=jD_Ne_1,\qquad
E_j=B^n(x_j,c\lambda_j^{-1}),\qquad
I_j=[t_0-c\lambda_j^{-2},t_0+c\lambda_j^{-2}].
\]
For each fixed $\lambda_k$, $Ug_{\lambda_k}(x,t)$
decays rapidly as $|x|\to\infty$, uniformly in $t\in I$.
Hence, for fixed $N$, we may choose $D_N$ sufficiently
large so that the sets $E_j$ are pairwise disjoint and
\[
\sum_{\substack{1\le k\le N\\k\ne j}}
|Ug_{\lambda_k}(x-x_k,t)|
\le\frac{c_0}{2}\lambda_j^{n/p+2/r},
\qquad (x,t)\in E_j\times I_j.
\]
Put $G_N(x)=\sum_{j=1}^N g_{\lambda_j}(x-x_j)$.
Frequency separation gives
\[
\|G_N\|_{B^\alpha_{p,u}}
\lesssim
\left\|\bigl(\lambda_j^\alpha
\|g_{\lambda_j}\|_p\bigr)_{j=1}^N\right\|_{\ell^u}
\lesssim N^{1/u}.
\]
On $E_j\times I_j$, \eqref{eq89} and the choice of $D_N$ give
\[
|UG_N(x,t)|\ge |Ug_{\lambda_j}(x-x_j,t)|
-\sum_{k\ne j}|Ug_{\lambda_k}(x-x_k,t)|
\ge\frac{c_0}{2}\lambda_j^{n/p+2/r}.
\]
Since the sets $E_j$ are disjoint,
\[
\|UG_N\|_{\mix{p}{r}(I)}^p
\gtrsim\sum_{j=1}^N
\lambda_j^{n+2p/r}|I_j|^{p/r}|E_j|
\sim N.
\]
Thus \eqref{eq88} implies $N^{1/p}\lesssim N^{1/u}$ uniformly
in $N$, and hence $u\le p$.
\end{proof}

\subsection{Limitations of the interpolation argument}\label{sec25}
We compare the necessary spatial exponent with the range obtained by
interpolating the global maximal estimates with the diagonal bilinear
estimates of Tao~\cite{Tao}. The restriction below concerns this choice
of interpolation inputs.

\begin{proposition}\label{prop13}
Suppose that $(W_q)$ holds for some $a_n\le q<b_n$.
Interpolating its global maximal consequences at $a>q$ with
the diagonal bilinear estimates at $b>b_n$ can lead to a
critical-line estimate only if
\[
p>\Phi_n(q)\ge\Phi_n(q_{\rm nec}(n)).
\]
\end{proposition}
\begin{proof}
Applying Proposition~\ref{prop1} with $\Pi=\pi_x$,
$p=q$ and radius $\sqrt{2}R$ gives \eqref{eq85}.
Hence $q\ge q_{\rm nec}(n)$. The interpolation parameters satisfy
\[
\frac1p=\frac{1-\theta}{a}+\frac\theta b,\qquad
\frac1r=\frac\theta b,\qquad 0<\theta<1.
\]
Since $1/p-1/r=(1-\theta)/a>0$,
\begin{equation}\label{eq90}
\frac qp+\frac{b_n-q}{r}
=1-(a-q)\left(\frac1p-\frac1r\right)
-\frac{b-b_n}{r}<1.
\end{equation}
On the critical line, this is equivalent to $p>\Phi_n(q)$.
Finally,
\[
\Phi_n'(q)
=\frac{8(n+1)}{[n(n+1)q-2(n^2+2n-1)]^2}>0
\qquad(a_n\le q<b_n),
\]
so $\Phi_n(q)\ge\Phi_n(q_{\rm nec}(n))$.
\end{proof}

By \eqref{eq44} and the monotonicity of $\Phi_n$,
\[
q_{\rm nec}(n)<\Phi_n(q_{\rm nec}(n))\le\Phi_n(q_n).
\]
On the critical line with $r\ge2$, Proposition~\ref{prop10} requires
$p\ge q_{\rm nec}(n)$, while Theorem~\ref{thm1} gives the sufficient
condition $p>\Phi_n(q_n)$. Even if $(W_{q_{\rm nec}(n)})$ were
available, the present interpolation would still demand
$p>\Phi_n(q_{\rm nec}(n))$. Thus the interval
\[
q_{\rm nec}(n)\le p\le\Phi_n(q_{\rm nec}(n))
\]
is not ruled out by the necessary conditions above and lies beyond this
maximal--diagonal interpolation argument. To make Progress into this interval,
we need additional estimates or a different use of the available
inputs. In particular, Proposition~\ref{prop13} does not exclude
interpolation with further, non-diagonal estimates.

\appendix

\section{Uniformity over measures}\label{sec27}\label{sec30}
Fix $n,q,C_0$ and $\eps>0$. Assume that, for each admissible measure $\mu$, estimate
\eqref{eq7} holds with a finite constant $C_\mu$ independent of $L$ and $h$. We prove that
this constant is uniform over all measures satisfying \eqref{eq8} with the fixed constant
$C_0$.

Otherwise, there would exist admissible measures $\mu_j$, scales $L_j\ge1$ and functions
$h_j$ with $\supp\widehat h_j\subset B^n(0,1)$ and $\|h_j\|_2=1$, such that
\[ \|Uh_j\|_{L^q(d(\mu_j)_{L_j})}>2^{2j}L_j^\eps. \]
The probability measure
\[ \mu=\sum_{j\ge1}2^{-j}\mu_j \]
is supported in the unit ball and satisfies the same Frostman bound:
\[ \mu(B(z,\rho))\le\sum_{j\ge1}2^{-j}C_0\rho^n=C_0\rho^n. \]
By positivity, $\mu_{L_j}\ge2^{-j}(\mu_j)_{L_j}$. Consequently,
\[ \|Uh_j\|_{L^q(d\mu_{L_j})}\ge2^{-j/q}\|Uh_j\|_{L^q(d(\mu_j)_{L_j})}>2^{(2-1/q)j}L_j^\eps. \]
Since $2-1/q>0$, no finite constant $C_\mu$ can satisfy \eqref{eq7}
for this measure, a contradiction.

\end{document}